%% file: article.tex
\documentclass[a4paper]{siamart251216}

\input{tex/shared.tex}

\begin{document}

\maketitle

\subimport{content}{abstract}

\subimport{content}{introduction.tex}

\subimport{content}{notation.tex}

\subimport{content}{strang-statement.tex}
\subimport{content}{Lipschitz-statement.tex}

\subimport{content}{WFEM-statement.tex}

\subimport{content}{implementation.tex}

\subimport{content}{experiments.tex}

\subimport{content}{final-comments.tex}
\section*{Declaration of AI use}
The authors wrote the manuscript and the numerical code themselves.
AI tools were used only to assist with checking the proofs, with formatting,
and with minor editorial changes, all of which the authors reviewed.

\bibliographystyle{tex/siamplain}
\bibliography{content/bibliography}

\pagebreak
\appendix
\renewcommand{\appendixname}{}
\renewcommand{\thesection}{SM.\arabic{section}}
\begin{center}
	\large \textbf{Supplementary Material}
\end{center}
\input{content/supplementary-content}

\end{document}

%% file: tex/shared.tex
\input{tex/header.tex}

\newcommand{\articleprefix}{}

\newsiamremark{remark}{Remark}
\AddToHook{env/remark/begin}{\crefalias{theorem}{remark}}
\newsiamremark{example}{Example}
\newsiamremark{hypothesis}{Hypothesis}
\crefname{hypothesis}{Hypothesis}{Hypotheses}
\newsiamthm{theo}{Theorem}
\newsiamthm{prop}{Proposition}
\newsiamthm{cor}{Corollary}
\newsiamremark{fact}{Fact}
\crefname{fact}{Fact}{Facts}

\headers{Variational crimes in FEM
  for nonlocal problems}{F. del Teso, S. Fronzoni, D. Gómez-Castro}

\title{
  Variational crimes in the finite-element method \\
  for nonlocal problems:
  \\ a piece-wise constant quadrature%
  \thanks{%
    \funding{This work was funded by the Agencia Estatal de Investigación of Spain under grants RYC2022-037317-I, PID2023-151120NA-I00, CNS2024-154515.}}}

\author{Félix del Teso\thanks{Departamento de Matemáticas, Universidad Autónoma de Madrid,
    Madrid, Spain (\email{felix.delteso@uam.es}, \url{https://sites.google.com/view/felixdelteso}).}
  \and Stefano Fronzoni\thanks{Department of Applied Mathematics, The Hong Kong Polytechnic
    University, Hong Kong (\email{stefano.fronzoni@polyu.edu.hk}, \url{https://stefanofronzoni.github.io}).}
  \and David Gómez-Castro\thanks{Departamento de Matemáticas, Universidad Autónoma de Madrid,
    and Instituto de Ciencias Matemáticas (ICMAT, CSIC-UAM-UC3M-UCM), Madrid, Spain
    (\email{david.gomezcastro@uam.es}, \url{https://gomezcastro.xyz}).}
}

\usepackage{amsopn}

\allowdisplaybreaks

\newcommand{\triangulation}{\mathcal T_h}
\newcommand{\plinear}[1]{\mathrm{PL}(#1)}

%% file: tex/header.tex
\usepackage{import}

\usepackage[T1]{fontenc}
\usepackage{amsmath}
\usepackage{amsfonts}
\usepackage{amssymb}
\usepackage{mathtools}
\usepackage{enumitem}
\usepackage{lipsum}

\usepackage{float}
\usepackage{graphicx}
\usepackage[caption=false]{subfig}
\usepackage{cleveref}
\makeatletter
\AtBeginDocument{%
  \patchcmd{\sf@subfloat}
    {\let\label=\subfloat@label}
    {\let\label=\subfloat@label\let\ltx@label=\subfloat@label}
    {}{\PackageWarningNoLine{header}{Could not patch subfig for \string\subref}}}
\makeatother

\usepackage[UKenglish]{babel}
\addto\captionsUKenglish{\renewcommand{\figurename}{Fig.}}

\usepackage{algorithm}
\makeatletter
\renewcommand{\ALG@name}{Algorithm}
\makeatother
\usepackage{algpseudocode}

\newlist{enumeratecases}{enumerate}{2}
\setlist[enumeratecases,1]{
	label=\textit{Case \arabic*\protect\thiscase},
	ref=\arabic*,
	align=left, leftmargin=0pt, labelindent=!,
	listparindent=\parindent, labelwidth=0pt, itemindent=!
}
\setlist[enumeratecases,2]{
	label= \textit{Case \theenumeratecasesi.\arabic*\protect\thiscase},
	ref=\theenumeratecasesi.\arabic*,
	align=left, leftmargin=0pt, labelindent=\parindent,
	listparindent=\parindent, labelwidth=0pt, itemindent=!
}
\newcommand{\case}[1][]{%
	\if\relax\detokenize{#1}\relax
		\def\thiscase{.}%
	\else
		\def\thiscase{: \protect #1.}%
	\fi
	\item}

\Crefname{enumeratecasesi}{Case}{Cases}
\Crefname{enumeratecasesii}{Case}{Cases}

\DeclareMathOperator{\diam}{diam}

\newcounter{hypothesis}

\newcommand{\defeq}{\coloneqq}

\renewcommand{\d}{\mathrm{d}}
\newcommand{\dd}{\mathop{}\!\d}
\newcommand{\dt}{\dd t}

\newcommand{\dx}{\dd x}
\newcommand{\dy}{\dd y}

\newcommand{\dr}{\dd r}

\newcommand{\R}{{\mathbb R}}
\newcommand{\Rd}{{\R^d}}

\newcommand{\dOmega}{d_\Omega}
\newcommand{\dreg}{\delta}

\newcommand{\dist}{\textrm{dist}}

\DeclareMathOperator{\supp}{supp}

\newlist{keylist}{enumerate}{1}
\setlist[keylist]{label=\textbf{[\thekeylisti]}, ref=\textbf{\thekeylisti}}

%% file: content/abstract.tex
\begin{abstract}
  Computing the stiffness matrix for non-local operators presents significant challenges sometimes overlooked in the finite-element literature. In these problems, the non-local nature of the interaction makes exact integration difficult to compute, requiring the use of numerical quadrature. However, the impact of quadrature errors on the convergence of such methods is not always analyzed in detail. This paper addresses this gap by providing a rigorous analysis of how numerical integration affects the overall approximation error in non-local finite-element formulations. We develop an
  easy-to-implement and performant
  computational strategy to handle these integrals and complement our theoretical findings with accurate numerical simulations.
  Our implementation is publicly available at
  \url{https://github.com/dgomezcastro/FEMFractionalQuadrature.jl}
\end{abstract}

\begin{keywords}integral fractional Laplacian; fractional Poisson equation; Finite-Element method; numerical quadrature
\end{keywords}

\begin{AMS}
  35K55; 35R11; 65N30
\end{AMS}

%% file: content/introduction.tex
\section{Introduction}
In this paper, we are interested in the numerical approximation of the solution of the Dirichlet problem for the fractional Laplacian, given by
\begin{equation} \label{eq:FracPoissonZeroOut}
	\left\{
	\begin{array}{ll}
		(-\Delta)^s u = f \quad & \textrm{in } \Omega,                        \\
		u = 0 \quad             & \textrm{in } \mathbb{R}^d \setminus \Omega,
	\end{array} \right.
\end{equation}
where $\Omega$ is a bounded open subset of $\R^d$, $f\in L^\infty(\R^d)$ and the fractional Laplacian is intended in its integral definition, given by
\begin{equation} \label{eq:FracLapInt}
	(-\Delta)^s u(x) = C_{d,s} \textrm{P.V.} \int_{\mathbb{R}^d} \frac{u(x)-u(y)}{|x-y|^{d+2s}} \dy, \quad \textup{with } C_{d,s} = \frac{4^s \Gamma(d/2 + s)}{\pi^{d/2} |\Gamma(-s)|}.
\end{equation}
In particular, our objective is to rigorously study the numerical approximations of the variational form of problem \eqref{eq:FracPoissonZeroOut} and how these affect standard and nonstandard finite-element methods of interest for the problem.
Integrating by parts, problem \eqref{eq:FracPoissonZeroOut} can be rewritten in weak form
\begin{equation} \label{eq:main_prob}
	\textrm{Find} \quad u \in V \quad \textrm{such that} \quad a(u, v) = b(v) \quad \text{for all } \quad v \in V,
\end{equation}
with
\begin{equation} \label{eq:BinFormFracLap}
	a(u,v) = \frac{C_{d,s}}{2} \iint\limits_{\mathbb{R}^d \times \mathbb{R}^d} \frac{(u(x) -u(y))(v(x) - v(y))}{|x-y|^{d+2s}} \dx \dy,
\end{equation}
$b(v) = \int_\Omega f v \dx$, and $V$ is the energy space defined in \eqref{def:V}.
As usual, $a: V \times V \to \mathbb{R}$ is a bilinear form, that we assume to be continuous and coercive on $V$, and $b: V \to \mathbb{R}$ is a linear and continuous functional.

In order to numerically approximate the problem, we take a standard Galerkin approach. For every $h > 0$, let $V_h \subset V$ be a finite-dimensional space.
Let us consider the approximation of the problem \eqref{eq:main_prob} in a FEM approximation sense, namely
\begin{equation} \label{eq:main_prob_FEM}
	\textrm{Find} \quad {u}_h \in V_h \quad \textrm{such that} \quad a({u}_h, v_h) = b(v_h) \quad \text{for all } \quad v_h \in V_h.
\end{equation}

Let us denote $N_h \coloneqq \textrm{dim}(V_h)$ and let us assume that $V_h$ has a basis, that we denote by $\{ \phi_i \}_{i=1}^{N_h}$. Then, the discrete problem \eqref{eq:main_prob_FEM} is equivalent to computing the vector $U$, solution of the linear system
\begin{equation} \label{eq: linear system}
	AU = B, \qquad A\in \mathbb{R}^{N_h \times N_h}, \quad A_{i,j} = a(\phi_j, \phi_i), \qquad B \in \mathbb{R}^{N_h}, \quad B_i = b( \phi_i),
\end{equation}
and then $u_{h} = \sum_{i=1}^{N_h} U_i \phi_i$.

The nature of the bilinear form \eqref{eq:BinFormFracLap} involving a double integral over $\mathbb{R}^d$ means that $A_{i,j}$ can rarely be computed exactly, even for simple basis functions $\phi_i, \phi_j$.
We remark that this problem was already present for local bilinear forms such as $a(v,w) = (M \nabla v, \nabla w)$ with $M$ not constant. The foundational paper by G. Strang \cite{STRANG1972689} studied the issue of not having $a(v,w)$ exactly computable by committing a so-called ``variational crime'', approximating $a(\cdot, \cdot)$.
As a matter of fact, even in our case, we need to introduce a computable approximation of the bilinear form $a$, which we will denote $a_\rho$, for a parameter $\rho \geq 0$. Hence, the approximated discrete problem becomes
\begin{equation} \label{eq:main_prob_FEM_Quad}
	\textrm{Find} \quad u_{h,\rho} \in V_h \quad \textrm{such that}
	\quad a_\rho(u_{h,\rho}, v_h) = b(v_h)
	\quad \text{for all } \quad v_h \in V_h.
\end{equation}
Consequently the linear system that one solves in this case would have the form \eqref{eq: linear system}, but the stiffness matrix would have elements $A_{i,j}^\rho = a_\rho(\phi_j, \phi_i)$.
If the right-hand side is also computed by quadrature, $B_i^\eta=b_\eta(\phi_i)$ (see \Cref{rem:rhs quadrature}).
While the error in $h$ is famously controlled by estimates in the spirit of Cea's lemma, our aim is to study the error in $\rho$ and how it affects the overall approximation of $u$ through $u_{h,\rho}$. Citing Strang \cite{STRANG1972689}, ``\textit{We want [\dots] to find out which violations of
	the rules still yield a convergent approximation. In other
	words we want to find out whether or not crime pays;
	fortunately for the finite-element method, it often does.}''

The Dirichlet problem \eqref{eq:FracPoissonZeroOut} for the fractional Laplacian in integral form has been widely studied in the last decade and finite-element methods have been designed for its resolution.
The pioneering works \cite{Borthagaray2017, Acosta2017784} first proposed  a piece-wise linear finite-element approximation $u_h$ of the weak solution $u$ for a Lipschitz domain $\Omega$. The authors  discussed their strategy for computing the stiffness matrix for the finite-element discretization of the problem in \cite[Section 5]{Borthagaray2017} and presented an implementation in \cite{Acosta2017784} in MATLAB (see also \cite[Chapter 5]{SauterSchwab2011}), without however going into the details of the variational crime that one commits in approximating the entries of the matrix and of the interaction between the finite-element discretization and the approximation of the bilinear form, as well the additional computational cost that this implies. Later the authors of \cite{Bonito2019} proposed an approximation of the integral fractional Laplacian using an explicit integral representation formula that allows to rewrite the bilinear form $a$ in the form $a(\phi, \psi) = c_s \int_0^\infty t^{2-2s} (-\Delta)(I - t^2\Delta)^{-1} \phi, \psi) \frac{\dt}{t}$; in their article they fully discuss the variational crimes committed in approximating such a formula, including a Strang lemma. Recently also the authors of \cite{Bahr2024} presented a $hp$-FEM discretization of the integral fractional Laplacian implemented in one dimension, discussing the error committed in approximating with a quadrature the bilinear form of the problem.

Our aim is to fully disclose the variational crimes that one commits in approximating directly the expression \eqref{eq:BinFormFracLap} by the most naive choice $a_\rho$ presented below in \eqref{eq:arho} and to study the interplay between the approximation parameter $\rho$ and the parameter $h$ of the finite-element discretization. Furthermore, in doing this we discuss both the standard piecewise linear finite-element approximation introduced by \cite{Borthagaray2017}, and the novel finite-element method with a weighted basis, called WFEM, recently presented in \cite{TesoFronzoniGomez-Castro}.
While for the former approach it is known that the convergence rates, in $s$-fractional Sobolev-Slobodeckij norm, are at best approximately $h^{\frac{1}{2}}$, for the latter the authors proved an improvement up to $h^{2-s}$ for the order of convergence in $h$, under extra assumption on the regularity of the domain $\Omega$ and the right-hand side datum $f$. The study of both these two cases will show how the approximation of the bilinear $a$ can significantly influence the overall error between $u_{h, \rho}$ and $u$. We will see how, while for a standard piece-wise element approximation the error introduced by $a_\rho$ is often negligible, for WFEM the choice of the parameter $\rho$  is crucial to observe the superlinear convergence in $h$.

The full numerical discretizations of $a$ available in the literature, mainly
\cite{Acosta2017784},
\cite[(51)-(54)]{Bonito2019} and \cite{Bahr2024}
are fairly elaborate to implement.
In this paper our aim is to discuss the most naïve of the possible approximations, given by piece-wise constant interpolation. Let $0<\rho \ll 1$, $x_k = \rho(k+\vartheta)$ for $k \in \mathbb Z^d$ and fixed $\vartheta\in[0,1)^d$. With $\varepsilon_\rho \in [\rho,1)$ and $R_\rho \in (1,\infty]$, we consider
\begin{equation}
	\label{eq:arho}
	a_\rho( \phi, \psi) \coloneqq
	\frac{C_{d,s}}{2}
	\sum_{\substack{
			x_{k}, x_\ell \in Q_{R_\rho}  \\
			|x_k - x_\ell|_\infty \ge \varepsilon_\rho
		}}
	\frac{
		(\phi(x_k) - \phi(x_\ell))(\psi(x_k) - \psi(x_\ell))
	}{
		|x_k - x_\ell|^{d+2s}
	} \rho^{2d},
\end{equation}
where we denote the cube $Q_{R} \coloneqq [-R,R]^d$. In fact, we recommend the use of $R_\rho = \infty$, which is computable as we will discuss in \Cref{sec:computational aspects}.
Since we are working on cubes, we will use the $\infty$-distance
\[
	|x|_\infty \coloneqq \max_{i = 1, \cdots, d} |x_i| \text{ for } x \in \mathbb R^d.
\]
Recall that this equivalent to the Euclidean distance of $\R^d$.

Furthermore, in \Cref{sec:computational aspects} we also discuss how we can rearrange the sum in $a_\rho$ to use FFT and the Riemann or Epstein zeta function to make the implementation more efficient.

The organization of the paper is as follows. In \Cref{sec:strang} we provide a general Strang-type lemma, that allows us to compare $u$ and $u_{h,\rho}$ as a function of the error between $a$ and $a_\rho$. In \Cref{sec:standard-fem} we provide precise results for the piece-wise linear finite elements. In \Cref{sec:WFEMIntro} we discuss the case of WFEM.
In \Cref{sec:computational aspects} we discuss the computational aspects.
In \Cref{sec: numerical experiments} we provide numerical experiments supporting our theoretical claims.
In \Cref{sec:extensions} we present extensions and open problems.
Most of the proofs have been delayed to the appendix.

\paragraph{Notation and functional setting}
We denote by $L^p(\Omega)$, for $p \in [1,\infty]$, the standard Lebesgue spaces endowed with the norm $\|\cdot\|_{L^{p}(\Omega)}$ and we use $(\cdot, \cdot)$ to denote the standard $L^2(\Omega)$ inner product. We introduce also the seminorm associated to the integral fractional Laplacian $
	[w]_{H^{s}(\mathbb{R}^d)} \defeq a(w,w)^{1/2}$. Accordingly, for $s \in (0,1)$ we define
\[
	H^s(\mathbb{R}^d) \defeq
	\left\{ w \in L^2(\mathbb{R}^d) \text{ such that } [w]_{H^{s}(\mathbb{R}^d)} < \infty \right\},
\]
endowed with the norm
$\|w\|_{H^{s}(\mathbb{R}^d)} \defeq
	\|w\|_{L^2(\mathbb{R}^d)} + [w]_{H^{s}(\mathbb{R}^d)}$.
We also introduce the corresponding energy space
\begin{equation}\label{def:V}
	V \defeq \widetilde H^s(\Omega) = \{ w \in H^s(\Rd) \text{ such that } w = 0 \text{ in } \Rd \setminus \Omega \}.
\end{equation}
The well-known fractional Poincaré inequality
\begin{equation} \label{eq:fractional Poincare}
	\| u \|_{L^2(\Omega)} \le C [u]_{H^s(\Rd)}, \qquad \forall u \in V,
\end{equation}
ensures that the seminorm \(\|\cdot\|_V\defeq[\cdot]_{H^s(\R^d)}\) is in fact an equivalent norm on \(V\) (see \cite{hitchhiker2012, David2021}).
As in \cite{TesoFronzoniGomez-Castro}, $W^{\alpha,\infty}(\Omega)=C^{m,\alpha-m}(\overline\Omega)$ for $\alpha>0$ and $m=\lceil\alpha\rceil-1$.

%% file: content/notation.tex
\paragraph{Finite elements}

We want to set up a finite-element method for problem \eqref{eq:FracPoissonZeroOut}. Our spaces $V_h$ will be constructed on triangulations. For us, a triangulation $\triangulation$ is a set of simplices, denoted also as elements, that are triangles if $d=2$ and tetrahedra if $d=3$, such that:
\begin{enumerate}
	\item for an element $K$, we denote by $h_K$ and $\xi_K$ respectively the diameter of $K$ and the diameter of the largest sphere inscribed in $K$. Set $h=\max_{K\in\triangulation}h_K$. If there exists a constant $\sigma>0$ independent of $h$ such that $\max_{K \in \mathcal{T}_h} \frac{h_K}{\xi_K} \leq \sigma$, we say that the triangulation is \textit{shape regular};
	\item if there are constants $c_1, c_2 > 0$ independent of $h$ such that $c_1 h \leq h_K \leq c_2 h$ for any element $K \in \mathcal{T}_h$, we say that the triangulation is \textit{quasi-uniform};
	\item if the closures of any two distinct elements either do not meet or meet in a face common to both (a vertex, an edge, and so on) with the same nodes, we say that such a triangulation is \textit{conforming}.
\end{enumerate}
Given a triangulation $\triangulation$ we define
\begin{equation}
	\Omega_h \defeq \operatorname{int}\!\left(\bigcup_{K\in\triangulation}\overline K\right),
	\qquad
	\plinear \triangulation
	\defeq
	\{ u \in C(\overline \Omega_h) :
	u|_{K} \text{ is affine for all } K \in \triangulation\}.
\end{equation}

%% file: content/strang-statement.tex
\section{A Strang-type lemma}\label{sec:strang}

The standard approach to estimates the error \(u - u_h\) is to use the so-called Céa's lemma (see, e.g., \cite[Theorem 2.4.1]{ciarletFiniteElementMethod2002}). Provided that we assume 
\begin{equation}
  \label{hyp:a coercive and continuous}
  \tag{A}
  \begin{gathered}
  a:V \times V \to \mathbb R \text{ bilinear and symmetric form such that} \\
  \alpha^* \|v\|_V^2 \le a(v,v)
  \qquad
  \text{ and }
  \qquad
  a(v,w) \le M \|v\|_V \|w \|_V
  \qquad
  \forall v,w \in V,
  \end{gathered}
\end{equation}
for positive constants \(\alpha^\ast\) and \(M\), then Céa's lemma assures that the solution of \eqref{eq:main_prob_FEM} satisfies
\begin{equation*}
  \| u - u_h \|_V \le \frac{M}{\alpha^*} \inf_{v_h \in V_h} \|u - v_h\|_V.
\end{equation*}

The standard generalisation of Céa's lemma to the study of \(u - u_{h,\rho}\) is Strang's lemma.
The usual formulation of this lemma requires that \(a_\rho\) also satisfies \eqref{hyp:a coercive and continuous}.
For problems involving the fractional Laplacian, a version of this result using the Balakhrisnan formula is given in \cite{Bonito2019}. A similar approach was used in \cite{Bahr2024} for a $hp$-FEM approximation of the integral fractional Laplacian in one dimension.
Since we want to implement the most naïve approach given by \eqref{eq:arho}, we want to avoid checking the coercivity of \(a_\rho\).

To avoid ``sweeping-under-rug'' the dependence of the coercivity constant on the regularity of the basis functions and the triangulation, we state a version of Strang's first lemma where we keep track of all the dependences following the classical proof. We will then compute the constants in the two examples below.

First, let us state our hypothesis on $a_\rho$ and the quantitative consistency error between \(a\) and \(a_\rho\) in the form
\begin{equation} \label{eq: continuity a a_rho} \tag{C}
\begin{gathered}
a_\rho: V_h \times V_h \to \mathbb R \text{ bilinear and symmetric form such that}
\\
  |a(\psi, \phi) - a_\rho(\psi, \phi)| \leq \omega_{a,X}(\rho) \| \psi  \|_X \| \phi \|_X
\end{gathered}
\end{equation}
where \(\omega_{a,X}\) is a modulus of continuity,
and \(X\) is a space of \ ``higher regularity'' functions such that \(V_h \subset X \subset V\).
Since \(V_h\) is finite-dimensional, let us consider the constant of norm-equivalence
\begin{equation}\label{eq:normeq}%
  \mathsf E(V_h,V,X) \defeq \sup_{\substack{v_h \in V_h \\ v_h \ne 0}} \frac{\|v_h\|_{X}}{\|v_h\|_{V}}.
\end{equation}
We will often denote this constant by \(\mathsf E_h\) for brevity. Following the classical proof, we have the classical Strang lemma in quantitative form.

\begin{lemma}[Strang-type lemma]
  \label{lem:strang}
  Assume \eqref{hyp:a coercive and continuous}, and let \(u\)
  be the solution of \eqref{eq:main_prob}. Fix $h > 0$,
  assume also \eqref{eq: continuity a a_rho}, 
  let \(\mathsf E_h = \mathsf E(V_h,V,X)\) be given by
  \eqref{eq:normeq}, and let \({\rho}>0\) be such that $
    \omega_{a,X}({\rho})\mathsf E_h^2 < \alpha^\ast$.
  Then, 
  $a_\rho$ is coercive with estimate
  \begin{equation*}
    a_\rho(v_h, v_h) \ge \big(\alpha^\ast-\omega_{a,X}(\rho)\mathsf E_h^2\big) \|v_h\|_V^{2} \quad \forall v_h \in V_h,
  \end{equation*}
  and thus, there exists
  a
  unique
  solution \(u_{h,\rho}\) of \eqref{eq:main_prob_FEM_Quad}. Moreover, the following a priori error estimate holds:
  \begin{equation}
    \label{eq:StrangEstim1}
    \begin{aligned}
      \bigl(\alpha^\ast-\omega_{a,X}(\rho)\mathsf E_h^2\bigr)
      \|u-u_{h,\rho}\|_V
      \le {} &
      \bigl(\alpha^\ast+M
      +2\omega_{a,X}(\rho)\mathsf E_h^2\bigr)
      \inf_{v_h\in V_h}\|u-v_h\|_V
      \\
             & {}+\omega_{a,X}(\rho)\mathsf E_h^2\|u\|_V.
    \end{aligned}
  \end{equation}
\end{lemma}

Let us now write a corollary where we apply this result to estimate how small $\rho$ must to not loose the order of convergence coming from Céa's lemma

\begin{corollary}
  \label{cor:strang}
  Let the hypotheses of \Cref{lem:strang} hold for $h > 0$ fixed.
  Additionally, assume that there exists a modulus of
  continuity \(\omega_u\) such that
  \[
    \inf_{v_h\in V_h}\|u-v_h\|_V \le \omega_u(h)< \alpha^\ast ,
  \]
  and assume that \(\rho>0\) is such that
  \begin{equation}
    \label{eq:rho_h with correct scaling}
    \omega_{a,X}(\rho)\mathsf E_h^2 \le \omega_u(h).
  \end{equation}
  Then the following a priori error estimate holds:  \begin{equation}
    \label{eq:StrangEstim2}
    \|u-u_{h,\rho}\|_V
    \le
    \frac{\alpha^\ast+M+\|u\|_V+2\omega_u(h)}
    {\alpha^\ast-\omega_u(h)}
    \,\omega_u(h).
  \end{equation}
\end{corollary}

The proofs of these results are provided in \Cref{sec:strang proof}.
\begin{remark}[Quadrature of the right-hand side]\label{rem:rhs quadrature}
  Under the hypotheses of \Cref{lem:strang}, let $b_\eta$ be a linear functional on $V_h$ that approximates $b$ by quadrature. Define
  \[
    q_h=\omega_{a,X}(\rho)\mathsf E_h^2,\qquad
    \ell_h=\sup_{0\ne w_h\in V_h}\frac{|b(w_h)-b_\eta(w_h)|}{\|w_h\|_V}.
  \]
  Let $\widetilde u=\widetilde u_{h,\rho,\eta}\in V_h$ solve
  $a_\rho(\widetilde u,w_h)=b_\eta(w_h)$ for all $w_h\in V_h$.
  By coercivity, $\widetilde u$ exists and is unique. Subtracting the two discrete equations and taking $w_h=z=\widetilde u-u_{h,\rho}$ gives
  $(\alpha^\ast-q_h)\|z\|_V^2\le (b_\eta-b)(z)\le\ell_h\|z\|_V$.
  Hence the triangle inequality and \eqref{eq:StrangEstim1} give
  \[
    (\alpha^\ast-q_h)\|u-\widetilde u\|_V
    \le (\alpha^\ast+M+2q_h)\inf_{v_h\in V_h}\|u-v_h\|_V
          +q_h\|u\|_V+\ell_h .
  \]
  Under the hypotheses of \Cref{cor:strang}, if also $\ell_h\le\omega_u(h)$, then
  \[
    \|u-\widetilde u\|_V\le
    \frac{\alpha^\ast+M+\|u\|_V+2\omega_u(h)+1}{\alpha^\ast-\omega_u(h)}\,\omega_u(h).
  \]
\end{remark}
\begin{remark}
  \label{rem:rho inoptimal}
  The use of the spatial embedding constant \(\mathsf E_h\) likely makes the choice of \(\rho_h\) in \eqref{eq:rho_h with correct scaling} not optimal.
\end{remark}

%% file: content/Lipschitz-statement.tex
\section{Variational crimes with piece-wise linear elements}\label{sec:standard-fem}
To work with an exact triangulation of the domain, we assume throughout
this section that $\Omega$ is a Lipschitz domain with piecewise-linear
boundary.
The energy space $V$ is given by \eqref{def:V}
and, for the remainder of this section, we set
\begin{equation}\label{def:VhX}
  \begin{gathered}
    \Omega_h=\Omega, \qquad
    X=\{v\in W^{1,\infty}(\Omega):\operatorname{Tr}v=0\},\\
    V_h=V_h^{\mathrm{FEM}}=\plinear{\triangulation}\cap H^1_0(\Omega)
         \mathrel{=}\plinear{\triangulation}\cap X.
  \end{gathered}
\end{equation}
We extend each function in $X$ by zero outside $\Omega$. The extension is Lipschitz on $\Rd$, and we set $\|v\|_X=\|v\|_{W^{1,\infty}(\Omega)}$.
With $\|v\|_V=[v]_{H^s(\Rd)}=a(v,v)^{1/2}$, we have $\alpha^{\ast}=M=1$.

The finite element approximation of the Dirichlet fractional Laplacian
in this setting has been extensively studied; see, for instance,
\cite{Borthagaray2017, Borthagaray2024, Acosta2017784}.
Besov and weighted Sobolev regularity estimates play a central role
in this analysis.
If $\Omega$ satisfies the exterior ball condition and $\|f\|_\star<\infty$,
\cite{Borthagaray2017} establishes the error estimate for sufficiently small $h$
\begin{equation}
  \label{eq:Acosta-Borthagaray error}
  \begin{aligned}
    \|u-u_h\|_V
     & = \inf_{v_h \in V_h} \|u-v_h\|_V \le \omega_u(h)
    \defeq C h^{\frac12} |\log h| \|f\|_{\star},
  \end{aligned}
\end{equation}
where $\|\cdot\|_{\star}$ denotes the norm in
$C^{\frac12-s}(\overline{\Omega})$ if $s\in(0,1/2)$,
in $L^\infty(\Omega)$ if $s=1/2$, and in
$C^\beta(\overline{\Omega})$, for some $\beta>0$,
if $s\in(1/2,1)$.

To apply
our Strang-type lemma
in \Cref{cor:strang}, we combine
\eqref{eq:Acosta-Borthagaray error} with bounds for
$\mathsf E_h$ and $\omega_{a,X}$.
The following theorem provides these bounds and a choice of the
quadrature parameters that preserves the finite element convergence rate.

\begin{theo}
  \label{thm:fem}
  Let $\Omega$ be a Lipschitz domain with piecewise-linear boundary,
  and let $V$, $\Omega_h$, $V_h$, and $X$ be defined by
  \eqref{def:V}--\eqref{def:VhX}.
  Let $a(\cdot,\cdot)$ be given by \eqref{eq:BinFormFracLap}.
  Fix $R_\Omega\ge1$ with $\Omega\subset Q_{R_\Omega}$.
  Let $a_\rho(\cdot,\cdot)$ be given by
  \eqref{eq:arho}, with parameters satisfying
  \begin{equation}\label{eq:optimalvalFEM}
    0<\rho\le\tfrac14,\qquad
    R_\rho\ge\max\{2R_\Omega,\rho^{-(1-s)/s}\},\qquad
    \varepsilon_\rho=\rho.
  \end{equation}
  Then the following statements hold:
  \begin{enumerate}[label=\textnormal{(\alph*)}, leftmargin=2.5em]
    \item Property \eqref{eq: continuity a a_rho} holds. More precisely, for all $\psi,\phi\in X$ we have that
          \begin{equation}
            \label{eq: quadrature error standard FEM}
            \begin{aligned}
            &|a(\psi,\phi)-a_\rho(\psi,\phi)|
             \le  \omega_{a,X}(\rho)\|\psi\|_X\|\phi\|_X & \\
                &\text{ with }\omega_{a,X}(\rho) \defeq
            C
            \begin{dcases}
              \rho
               & \text{if } s<\tfrac12, \\
              \rho(1+|\log\rho|)
               & \text{if } s=\tfrac12, \\
              \rho^{2(1-s)}
               & \text{if } s>\tfrac12.
            \end{dcases}
          \end{aligned}
          \end{equation}

    \item There exists a constant $C_{\mathrm{inv}}=C(d,s,\Omega,\sigma,c_1,c_2)>0$,
          independent of $h$ and $\rho$, such that
          \begin{equation}
            \label{eq: norm equivalence constant standard FEM}
            \mathsf E_h
            \defeq
            \sup_{\substack{v_h\in V_h\\v_h\ne0}}
            \frac{\|v_h\|_X}{\|v_h\|_V}
            \le C_{\mathrm{inv}}h^{-\frac d2-(1-s)}.
          \end{equation}
  \end{enumerate}
  Moreover, under the hypotheses of \eqref{eq:Acosta-Borthagaray error},
  let $\omega_u$ be given by that estimate.
  For each sufficiently small $h>0$ such that $\omega_u(h)< 1$,
  choose $\rho$ as in \eqref{eq:optimalvalFEM} satisfying $\omega_{a,X}(\rho)\mathsf E_h^2 \le \omega_u(h)$.
  Then, we have that
  \[
    \|u-u_{h,\rho}\|_V \le \frac{2+\|u\|_V +2 \omega_u(h)}{1-\omega_u(h)}\omega_u(h).
  \]

\end{theo}

\noindent The proof of this result can be found in the Supplementary Material, \Cref{sec:FEM proof}.

\begin{remark}
  We would like to highlight that
  \begin{enumerate}[label=\textnormal{(\roman*)}]
    \item In \eqref{eq:a-arho piece-wise linear in R eps and rho}, we derive a consistency estimate in terms of $\rho$, $R_\rho$, and $\varepsilon_\rho$. The chosen scalings of $R_\rho$ and $\varepsilon_\rho$ bound the terms with large $|x_k-x_\ell|$ and those near the diagonal, and give \eqref{eq: quadrature error standard FEM}.
    \item The test in \Cref{Fig:quadrature_convergence_rho_2d} uses a function that is singular
          at the boundary, and the observed exponents agree with \eqref{eq: quadrature error standard FEM}.
          We do not have a proof of a similar estimate for weighted functions.
    \item Combining the consistency estimate
          \eqref{eq: quadrature error standard FEM} with the bound on
          \(\mathsf E_h\), we obtain the following sufficient condition
          for \(\omega_{a,X}(\rho)\mathsf E_h^2 \le \omega_u(h)\):
          \begin{equation}
            \rho \le \widetilde{C}
            \left(
            h^{\frac{5}{2}+d-2s} |\log h| \|f\|_{\star}
            \right)^{\frac{1}{\min\{1,2(1-s)\}}},
            \qquad s \neq \tfrac12,
          \end{equation}
          where $\widetilde C>0$ is sufficiently small and depends on the constants in the approximation, consistency and inverse estimates.

          However, as noted in \Cref{rem:rho inoptimal},
          our numerical experiments suggest that this restriction
          on \(\rho\) is not sharp: substantially larger values of
          \(\rho\) appear sufficient to preserve the finite element
          convergence rate.
  \end{enumerate}

\end{remark}

%% file: content/WFEM-statement.tex
\section{Variational crimes with weighted finite-elements}
\label{sec:WFEMIntro}

In \cite{TesoFronzoniGomez-Castro} the authors introduce a finite-element method that uses weighted basis to reproduce the boundary behaviour of the solution, and they obtain improved convergence rates with the piece-wise linear basis described above.
Let us describe the main ideas. 
Denote the distance function to $\R^d \setminus \Omega$ be denoted by
$$
\dOmega(x) \coloneqq \dist(x , \mathbb R^d \setminus \Omega).
$$
and consider a regularised distance function $\delta$ satisfying for some  $c, c_j > 0$:
\begin{equation}
  \tag{\ensuremath{\mathrm{A}_\delta^\sigma}}\label{as:delta}
  \begin{aligned}
    & \delta \in C^\infty(\Omega) \cap W^{\sigma,\infty}(\Omega) \textup{ with }
    \tfrac{1}{c} d_\Omega \leq \delta \leq c\, d_\Omega \textup{ in } \Rd \textup{ and}
    \\
    & \textup{$|D^j \delta| \leq c_j \delta^{\sigma - |j|}$ in  $\Omega$ for all multi-indices $j$ with $|j| > \sigma$}.
  \end{aligned}
\end{equation}
The existence of a function $\delta$ satisfying \eqref{as:delta}, under regularity assumptions on the domain $\Omega$, is discussed in \cite[Lemma A.2]{AbatangeloRos-Oton2020}.
In \cite[Theorem 1.4]{AbatangeloRos-Oton2020} the authors proved the following higher regularity result, valid for a regularized distance \(\delta\) satisfying \eqref{as:delta} with \(\sigma = \gamma + 1\):
\begin{equation}
  \label{eq:AbatangeloRosOton results}
  \partial \Omega \in C^{\gamma+1}, \ f \in C^{\gamma-s} (\overline{\Omega})
  \ \Longrightarrow
  \frac{u}{\delta^s} \in W^{\gamma,\infty}(\Omega) ,
\end{equation}
for any \(\gamma > s\) such that \(\gamma, \gamma \pm s \notin \mathbb N\).
We take a mesh of a larger domain that contains $\overline\Omega$ and keep only the simplices $K$ that meet $\Omega$, that is, with $\operatorname{int}(K)\cap\Omega\ne\emptyset$. These active simplices form the mesh $\triangulation$.
In this setting we use the energy space $V$ given by \eqref{def:V} and set
\[
  \Omega \subseteq \Omega_h,
  \qquad
  V_h \defeq  \dreg^s \plinear{\triangulation} = \{ \dreg^s \varphi : \varphi \in \plinear{\triangulation}\} ,
  \quad
  \text{and}
  \quad
  X = \dreg^s W^{1,\infty}(\Omega) .
\]
We extend the functions in $V_h$ and $X$ by zero outside $\Omega$.
and we set the norm
\begin{equation}
  \label{eq:weight W 1 infty}
  \|v\|_{X} \defeq \|v / \dreg^s \|_{W^{1,\infty}(\Omega)}.
\end{equation}
Assume $\gamma\in(s,3)$, $\gamma,\gamma\pm s\notin\mathbb N$,
$f\in W^{\gamma-s,\infty}(\Omega)$, $\partial\Omega\in C^{\gamma+1}\cap C^{1,1}$,
and \eqref{as:delta} with $\sigma=\gamma+1$. For sufficiently small $h$,
\cite[Corollary 1.10]{TesoFronzoniGomez-Castro} gives
\begin{equation}
  \label{eq:wFEM rate u - uh}
  \begin{aligned}
    \inf_{v_h \in V_h} [ u - v_h ]_{H^s (\Rd)}
    & \le \omega_u(h) \defeq C h^{\min\{2-s,\gamma-s\}} \|f\|_{W^{\gamma-s,\infty}({\Omega})}.
  \end{aligned}
\end{equation}
Therefore, for smooth enough $f$ and $\partial \Omega$ the $H^s$ approximation error is bounded by a constant times $h^{2-s}$.
We expect the consistency rates in \eqref{eq: quadrature error standard FEM} to also hold on $X$. \Cref{Fig:quadrature_convergence_rho} tests this for the solution on the ball.

In \Cref{sec:WFEM constant} we prove the following estimate of $\mathsf E_h$ in this context.
For each $K\in\triangulation$, let
\[
  r_{K}=\sup_{x\in K\cap\Omega}\dist\bigl(x,\partial(K\cap\Omega)\bigr),
  \qquad r_h=\min_{K\in\triangulation}r_{K} .
\]
That is, $r_K$ is the radius of the largest ball contained in $K\cap\Omega$.
Under the above domain assumptions, for $0<h\le1$,
\begin{equation}
  \label{eq: norm equivalence constant WFEM}
  \mathsf E_h \le C r_h^{-d/2-1}.
\end{equation}
If $r_h\ge ch$ uniformly in $h$, this gives $\mathsf E_h\le C h^{-d/2-1}$.
Notice this is an additional requirement in the construction of the mesh.
If, in addition, the right-hand side is computed exactly, weighted consistency holds and $\rho$ satisfies \eqref{eq:rho_h with correct scaling}, then \Cref{cor:strang} gives the approximation rate in \eqref{eq:wFEM rate u - uh}.

%% file: content/implementation.tex
\section{Computational aspects} \label{sec:computational aspects}
Let us now give a detailed account of how to commit the variational crimes.
\subsection{Computation of the bilinear form}
Let us now describe how to implement the bilinear form $a_\rho$.
Suprisingly, the implementation is possible, simpler, and more efficient when $R = +\infty$.
As we will show now this apparently infinite sum can be computed with finitely many operations, up to the approximation of a constant.
Expanding the sum
\begin{align*}
  a_\rho(\phi, \psi) & = \rho^{2d} \sum_{k,l \in \mathbb Z^d} (\phi(x_k) - \phi(x_l))(\psi(x_k) - \psi(x_l)) K_\rho(x_k - x_l)
  \\
                     & =2\left( \rho^d \sum_{l \in \mathbb Z^d} K_\rho(\rho l)  \right) \left(\rho^d \sum_{k\in \mathbb Z^d} \phi(x_k)\psi(x_k)\right)
  \\
                     & \quad -2 \rho^d \sum_{k \in \mathbb Z^d} \phi(x_k) \left( \rho^d \sum_{l\in \mathbb Z^d} \psi(x_l) K_\rho(x_k - x_l) \right)
\end{align*}
When $\phi$ and $\psi$ are supported inside of a bounded domain $\Omega$, all the sums are finite except for
\begin{align*}
  C_K \coloneqq \rho^d \sum_{l \in \mathbb Z^d} K_\rho(\rho l)
\end{align*}
In dimension $d=1$ we can take advantage of the Riemann zeta function
\[
  \zeta(\nu) \coloneqq \sum_{k=1}^\infty k^{-\nu}, \qquad \nu>1.
\]
For $d > 1$ the corresponding function is the so-called Epstein zeta function for our purposes can be simplied to
\[
  Z(d,\nu) \coloneqq \sum_{k \in \mathbb Z^d \setminus \{0\}} |k|^{-\nu}, \qquad \text{ where } \nu > d.
\]
Notice that $Z(1,\nu) = 2 \zeta(\nu)$.

Numerical schemes for the computation of this constant have been developed recently, and an open-source \texttt{C} package is available on Github (see \cite{buchheit2026epstein} for the mathematical theory and \cite{epsteinlib} for the code repository).
The Riemann zeta function is computed in the order of nano-seconds (\texttt{ns}) whereas the Epstein zeta function is evaluated in the order of micro-seconds (\texttt{$\mu$s}). This computation needs to be done only once in the computation of the stiffness matrix, and hence it is negligible with respect to the other computation.
We have wrapped the \texttt{epsteinlib} package into \texttt{julia}, as \texttt{EpsteinLib.jl} (see \cite{epsteinlib.jll}), and used it for the implementation of our discretization of the fractional Sobolev bilinear form.
Notice that if
\[
  K_\rho(z) = \frac{C_{d,s}}{2}
  \begin{dcases}
    |z|^{-d-2s} & \text{if } |z|_\infty \ge \varepsilon_\rho \\
    0           & \text{otherwise},
  \end{dcases}
\]
then we only to remove a few summands from the zeta function
\begin{equation}
  \label{eq:C_K}
  C_K = \frac{C_{d,s}}{2} \rho^{-2s} \Bigg(Z(d,d+2s) - \sum_{\substack{k\in \mathbb Z^d \\ 0 < |k|_\infty < \frac{\varepsilon_\rho}{\rho}}} |k|^{-d-2s} \Bigg).
\end{equation}
In fact in our experiments we take $\varepsilon_\rho = \rho$, so there is no substraction.

Lastly, let us denote the convolution operator $\circledast$ as
\begin{equation}
  \label{eq:phi_conv}
  (\psi \circledast K_\rho)(x) \coloneqq \rho^d \sum_{l\in \mathbb Z^d} \psi(x_l) K_\rho(x - x_l).
\end{equation}
This convolutions can be very efficiently computed using FFT specially using GPUs. In our implementation we have taken advantage of the \text{cuda} implementation of FFT available in \texttt{julia}.

In dimension $d=1$ the convolution can be easily implemented in \texttt{julia} through the use of symmetric Toepliz matrices, implemented in \texttt{ToeplizMatrices.jl}. This packages uses FFT for a very efficient and convenient computation (see \cite{Grenander1984}).

In each algorithm, $\mathcal G_\rho=\{y_1,\ldots,y_{M_\rho}\}$ is the set of quadrature points in the supports of the basis functions involved.
\begin{algorithm}
  \caption{Computation of $a_\rho(\phi, \psi)$ \eqref{eq:arho}}
  \label{alg:arho computation}
  \begin{algorithmic}[1]
    \State $\texttt{C}_{\texttt{K}} \gets$ \eqref{eq:C_K} \Comment{Riemann/Epstein zeta function }
    \State $\mathcal G_\rho \gets \{x_k:k\in\mathbb Z^d\} \cap (\supp (\phi) \cup \supp(\psi))$ \Comment{quadrature points}
    \State
    \State \texttt{phi}, \texttt{psi} $\gets (\phi(y_q))_{q=1}^{M_\rho}, (\psi(y_q))_{q=1}^{M_\rho}$
    \State \texttt{psi}$_{\texttt{conv}} \gets ((\psi \circledast K_\rho)(y_q))_{q=1}^{M_\rho}$ given by \eqref{eq:phi_conv}  \Comment{convolution via FFT using \texttt{psi}$^a$}
    \label{line:convolution}
    \State
    \Function{$H^s$ semi product}{$\rho$, \texttt{phi}, \texttt{psi}, \texttt{psi}$_{\texttt{conv}}$}
    \State $\texttt{I}_1 \gets \texttt{C}_\texttt{K} \rho^d \;
      \; (\texttt{phi} \cdot \texttt{psi})$
    \State $\texttt{I}_2 \gets \rho^d \; (\texttt{phi} \cdot \texttt{psi}_{\texttt{conv}})$
    \State \Return $2 (\texttt{I}_1 - \texttt{I}_2) $
    \EndFunction
  \end{algorithmic}
  $^a$suitable values of $K_\rho$ are pre-loaded when initializing $\mathcal G_\rho$.
\end{algorithm}

  To compute \eqref{eq:phi_conv} with the FFT, we store $\psi$ on $\mathcal G_\rho$ and $K_\rho$ on $\mathcal G_\rho-\mathcal G_\rho$ as rectangular arrays. In each dimension, we pad both arrays with zeros to at least the sum of their lengths minus one. The FFT of the kernel can be computed once and reused. Finally, we keep the values of the convolution at the points of $\mathcal G_\rho$.

We present the algorithms as \Cref{alg:arho computation,alg:assembky stiffness matrix}.

\begin{algorithm}
  \caption{Assembly of the stiffness matrix for the fractional
    Dirichlet problem \eqref{eq:FracPoissonZeroOut}}
  \label{alg:assembky stiffness matrix}
  \begin{algorithmic}[1]%
    \Function{Assemble}{}
    \State $\texttt{A} \gets \textbf{0}_{N_h \times N_h}$ \Comment{stiffness matrix}
    \State $\mathcal G_\rho \gets \{x_k:k\in\mathbb Z^d\} \cap (\cup_{i=1}^{N_h}\supp (\phi_i) )$ \Comment{quadrature points}
    \State $\texttt{Phi}[q,i] \gets \phi_i(y_q),\quad 1\le q\le M_\rho,\ 1\le i\le N_h$
    \State
    $\texttt{C}_{\texttt{K}} \gets$ \eqref{eq:C_K}
    \State
    \For{$\texttt{i}=1, \cdots N_h$}
    \State $\texttt{phi}_{\texttt{i}} \gets \texttt{Phi}[:, i]$
    \State $\texttt{phi}_{\texttt{i,conv}} \gets ((\phi_i \circledast K_\rho)(y_q))_{q=1}^{M_\rho}$ given by \eqref{eq:phi_conv} \For{$\texttt{j}=\texttt{i}, \cdots N_h$}
    \State $\texttt{phi}_{\texttt{j}} \gets  \texttt{Phi}[:, j]$
    \State $\texttt{A}[i, j] \gets H^s \textsc{ semi product}(\rho, \texttt{phi}_{\texttt{j}}, \texttt{phi}_{\texttt{i}}, \texttt{phi}_{\texttt{i,conv}})$

    \EndFor
    \EndFor

    \State \Return $\texttt{Symmetric(A)}$
    \EndFunction
  \end{algorithmic}
\end{algorithm}

\subsection{Computing the right-hand side of \texorpdfstring{\eqref{eq: linear system}}{\ref{eq: linear system}}}

We comment on the computation of the terms $\int_\Omega f \phi_i \dx$, where $\phi_i$, $i=1, \dots, N_h$ are the elements of a basis for the finite dimensional space $V_h$; these terms are the entries of the right-hand side vector of the problem written in linear system form \eqref{eq: linear system}. The strategy to compute these quantities strongly depends on whether we are using a FEM or a WFEM approach.

In a standard finite element setting the elements of a basis for $V_h$ $\{ \phi_i \}_{i=1}^{N_h}$ are piecewise linear functions and common practice is choosing a nodal basis: $\phi_i = \varphi_i \in \plinear \triangulation$ such that $\varphi_i(x_j^h) = \delta_{i,j}$, where $\{x_j^h\}_{j=1}^{N_h}$ are the interior mesh vertices.  With this choice the right-hand side vector $B$ in \eqref{eq: linear system} is assembled straightforwardly (see \cite[Section 5]{Borthagaray2017}).

In the case of WFEM, the approximation of the entries $B_i = \int_\Omega f \phi_i \dx$ is a non-trivial matter and in general they require to commit another variational crime. In this case the elements of  $\{ \phi_i \}_{i=1}^{N_h}$ have only $C^s$ regularity because $\phi_i=\delta^s\varphi_i$, with one hat function $\varphi_i$ for each vertex of the active mesh, where $\delta$ is the regularised distance function defined in \eqref{as:delta}.
If $f\in C^s(\overline\Omega)$, then so is $f\phi_i$. In fact, using suitable quadrature rules based on function values at $n$
points, the integral of a $C^s$ function is approximated with error of order $\mathcal{O}(n^{-s/d})$ (see \cite[Section 2.1]{DavisRabinowitz1984} or more recently \cite{Bakhvalov}). This fact makes the computation of the entries $B_i$ particularly delicate for small fractional orders. The error constant depends on $\|f\phi_i\|_{C^s}$. For the resulting error in the right-hand side see \Cref{rem:rhs quadrature}.

  In dimension $d=1$, in the special case of $f$ constant, the entries $B_i$ can be computed exactly even in the case of WFEM. This case  is one for which we will test our method, because an explicit solution to \eqref{eq:main_prob} is known, therefore we further comment on it. As a matter of fact, if $f$ is constant the computation of $B_i$ in one dimension reduces to integrals of the form
  \begin{equation*}
    \int_a^b \delta(x)^s \dx \quad \textrm{and} \quad \int_a^b \delta(x)^s x \dx,
  \end{equation*}
  since an element of the basis of $V_h$ has the form $\phi_i = \delta^s \varphi_i$, for $\varphi_i \in \plinear \triangulation$.

  If, for example, $\Omega=(-1, 1)$, and $\delta(x) = 1-|x|^p$ ($p=4$ in our WFEM experiments), one can explicitly compute the following primitives: for $0\leq x\leq 1$
  \begin{gather*}
    G_1(x) = x \, \,  _2F_1 \left(\frac{1}{p}, -s; 1+\frac{1}{p}; x^p \right), \quad G'_1(x) = (1-x^p)^s, \\ G_2(x) = \frac{x^2}{2} \, \, _2F_1\left( \frac{2}{p}, -s; 1 + \frac{2}{p}; x^p \right), \quad G'_2(x) = x(1-x^p)^s,
  \end{gather*}
  where $_2F_1$ is the Gaussian hypergeometric function.

%% file: content/experiments.tex
\section{Numerical experiments} \label{sec: numerical experiments}
In this section we report numerical results in one and two dimensions for different fractional orders $s\in (0,1)$.
We have made the codes in this paper available in \cite{repoofthispaper}.
We study the effect of approximating $a$ with $a_\rho$ and the interplay between the convergence in $\rho$ and in $h$ both for FEM and WFEM.

An explicit solution to
\eqref{eq:FracPoissonZeroOut} is known to exist if $\Omega = B_r(x_0)$ and $f=1$ (see \cite{RosOtonSerra2014}) and it is given by
\begin{equation*}
  \label{eq:explicitSol}
  u^{\ast}(x) = c_{d,s} (r^2 - |x-x_0|^2)_{+}^s,
  \qquad \text{ where }
  c_{d,s} = \frac{\Gamma(d/2)}{2^{2s} \Gamma((d+2s)/2) \Gamma(1+s)}.
\end{equation*}
Notice that, since $u^\ast$ is an exact solution $a(u^\ast, u^\ast) = \int_\Omega u^\ast (x) \dx$ and since $u^\ast$ is radially symmetric, this last value can be computed explicitly.
Furthermore, in dimensions $d=1$ and $d=2$ we have the explicit closed formulas
\begin{equation} \label{explicit integral sol}
  \int_{B_r(x_0)} u^\ast (x) \dx =
  \begin{dcases} c_{1,s} \frac{\sqrt{\pi} r^{2s+1} \Gamma(s+1)}{\Gamma(s+3/2)}, & \textrm{for } d=1, \\
                 c_{2,s} \frac{\pi r^{2s+2}}{s+1},                              & \textrm{for } d=2.
  \end{dcases}
\end{equation}

\subsection{Convergence of \texorpdfstring{$a_\rho$}{arho} to \texorpdfstring{$a$}{a}}

\begin{figure}[t]
  \centering
  \subfloat[$d=1$, $\Omega=(-1,1)$, $\rho=2^{-n}$, $n=1,\ldots,21$.\label{Fig:quadrature_convergence_rho_1d}]{%
    \includegraphics[width=0.48\textwidth]{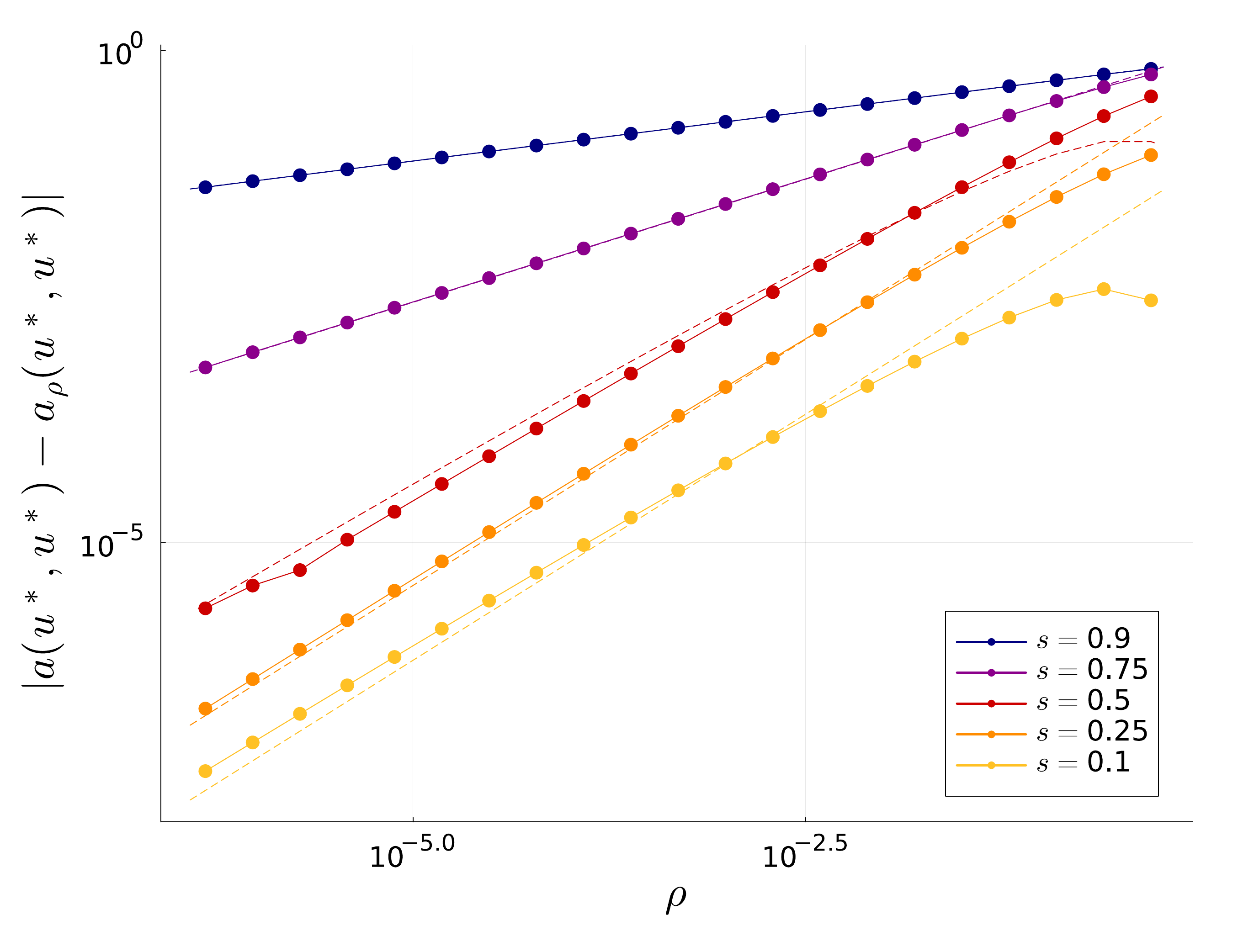}}
  \hfill
  \subfloat[$d=2$, $\Omega=B_1(0)$, $\rho=2^{-n}$, $n=1,\ldots,11$.\label{Fig:quadrature_convergence_rho_2d}]{%
    \includegraphics[width=0.48\textwidth]{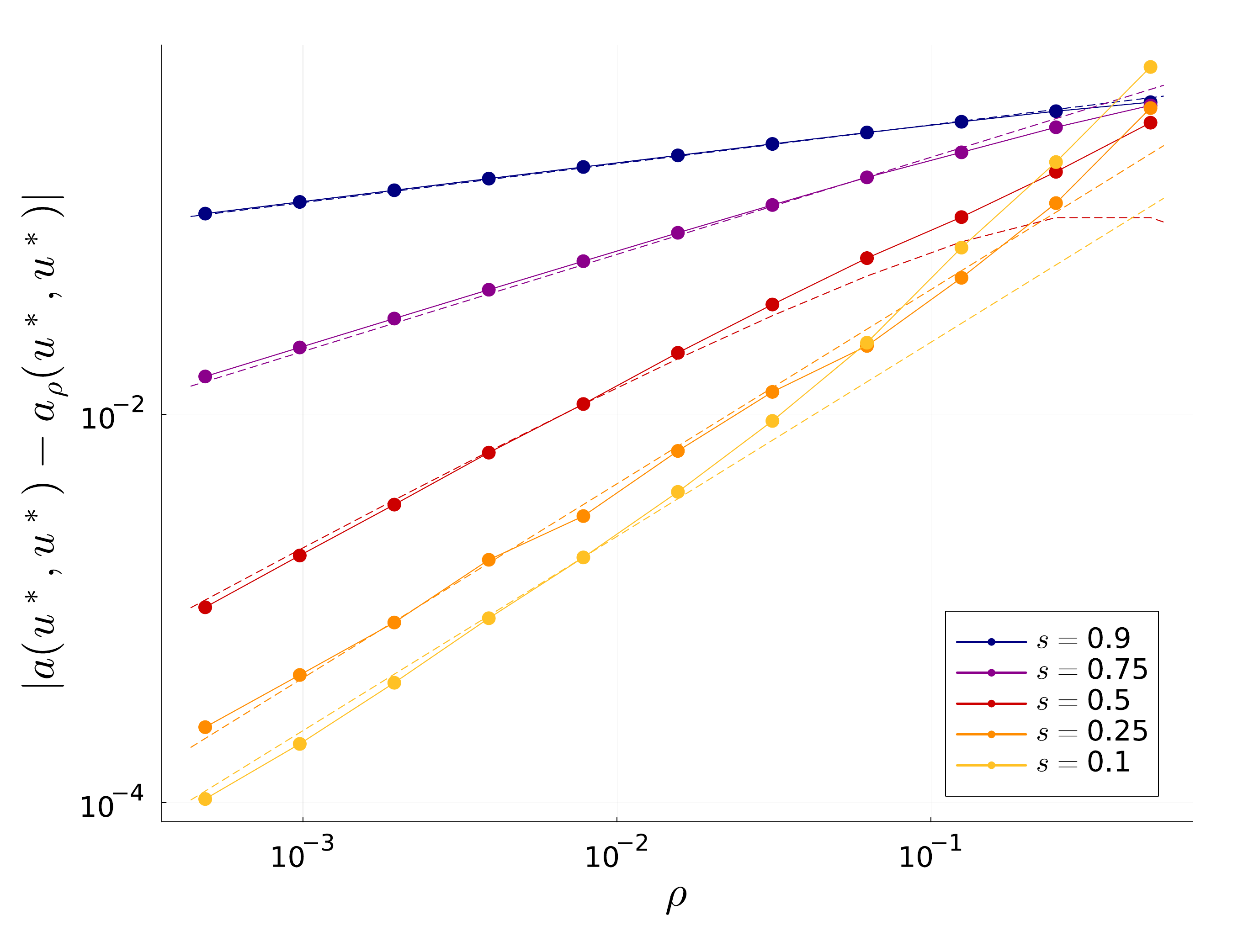}}
  \caption{Convergence of $a_\rho$ to $a$ for different fractional orders $s$. Dashed lines show the exponents in \eqref{eq: quadrature error standard FEM}.}
  \label{Fig:quadrature_convergence_rho}
\end{figure}

In Figure \ref{Fig:quadrature_convergence_rho_1d}, using the explicit expression \eqref{explicit integral sol} for $a(u^\ast, u^\ast)$ we report the observed convergence rates for $a_\rho(\cdot, \cdot)$. The observed slopes agree with the exponents in \eqref{eq: quadrature error standard FEM}.
Notice, however, that \eqref{eq: quadrature error standard FEM} is for Lipschitz functions, whereas $u^*$ is only $C^s$.
Moreover, the efficiency of our implementation, that takes advantage of all the computation consideration that we have highlighted in \Cref{sec:computational aspects}, allows us to prescribe an extremely fine grid for the quadrature of the bilinear form.

In \Cref{Fig:quadrature_convergence_rho_2d} we report the results of convergence in the two-dimensional case. Comments similar to those made in one dimension also apply here.

\subsection{Convergence of \texorpdfstring{$u_{h, \rho}$}{u h,rho} to \texorpdfstring{$u$}{u} for FEM and WFEM}

We now report the results regarding the convergence of $u_{h, \rho}$ to $u$.
For $e_h=u^\ast-u_{h,\rho}$, we approximate $\|e_h\|_{L^2(\Omega)}$ by quadrature and define the sampled energy error by
\begin{equation}
  \label{eq:sampled energy error}
  E_{h,\rho}(\rho_{\rm eval})=a_{\rho_{\rm eval}}(e_h,e_h)^{1/2}.
\end{equation}
Each curve corresponds to the spacing $\rho$ used to assemble the stiffness matrix. The spacing $\rho_{\rm eval}$ used to measure the error is the same for all $h$. In 2D, the normalization of the energy only shifts the curves up or down for each $s$.
In fact, for FEM and WFEM
upper bounds
for both $[u_h - u]_{H^s(\mathbb{R}^d)}$ and $\| u_h - u \|_{L^2(\Omega)}$ are available. We reported the estimates of $[u_h - u]_{H^s(\mathbb{R}^d)}$ for FEM and WFEM in \eqref{eq:Acosta-Borthagaray error} and \eqref{eq:wFEM rate u - uh} respectively.
For FEM on a smooth domain, assume $f\in H^r(\Omega)$, $r\ge -s$, and fix $0<\varepsilon<1/2$. For the exact Galerkin solution, \cite[Theorem 3.1 and Proposition 3.8]{BonitoNochetto2018} gives
\begin{equation} \label{eq: convergence L2 for FEM}
  \| u - u_h \|_{L^2(\mathbb{R}^d)} \leq C_\varepsilon h^{\alpha + \beta} \| f \|_{H^r(\Omega)}, \quad \alpha=\min\left(s+r, \tfrac{1}{2} - \varepsilon \right), \beta = \min \left( s, \tfrac{1}{2} - \varepsilon \right),
\end{equation}
where $C_\varepsilon$ also depends on the domain, order, dimension and mesh regularity, and tends to infinity as $\varepsilon\to0$. For WFEM, assume the hypotheses of \eqref{eq:wFEM rate u - uh}, and also that $\partial\Omega\in C^{2,1}$ and that \eqref{as:delta} holds with $\sigma=3$. Then \cite[Theorem 1.11]{TesoFronzoniGomez-Castro} gives
\begin{equation*}
  \|u - u_h\|_{L^2(\R^d)} \le C_\alpha h^{\min\{2-s, \gamma -s\} + \alpha}
  \|f\|_{W^{\gamma-s,\infty}({\Omega})}
\end{equation*}
for every $\alpha\in(0,s(4-2s)/(4+d))$. For comparison, the $L^2$ plots in the supplementary material also show the slope $2$ suggested in \cite{TesoFronzoniGomez-Castro}.

\medskip
On the horizontal axes, $h$ is the length of the subintervals in 1D, and the side of the squares of the uniform mesh of $(-1,1)^2$ for 2D WFEM. For 2D FEM, we ask the mesh generator for triangles of area at most $h^2/2$.

\begin{figure}[tp]
  \centering
  \subfloat[Sampled energy error, dashed lines: $Ch^{1/2}$.\label{fig:convergence_h_rho_onedimension_Hs_1}]{%
    \includegraphics[width=0.48\textwidth]{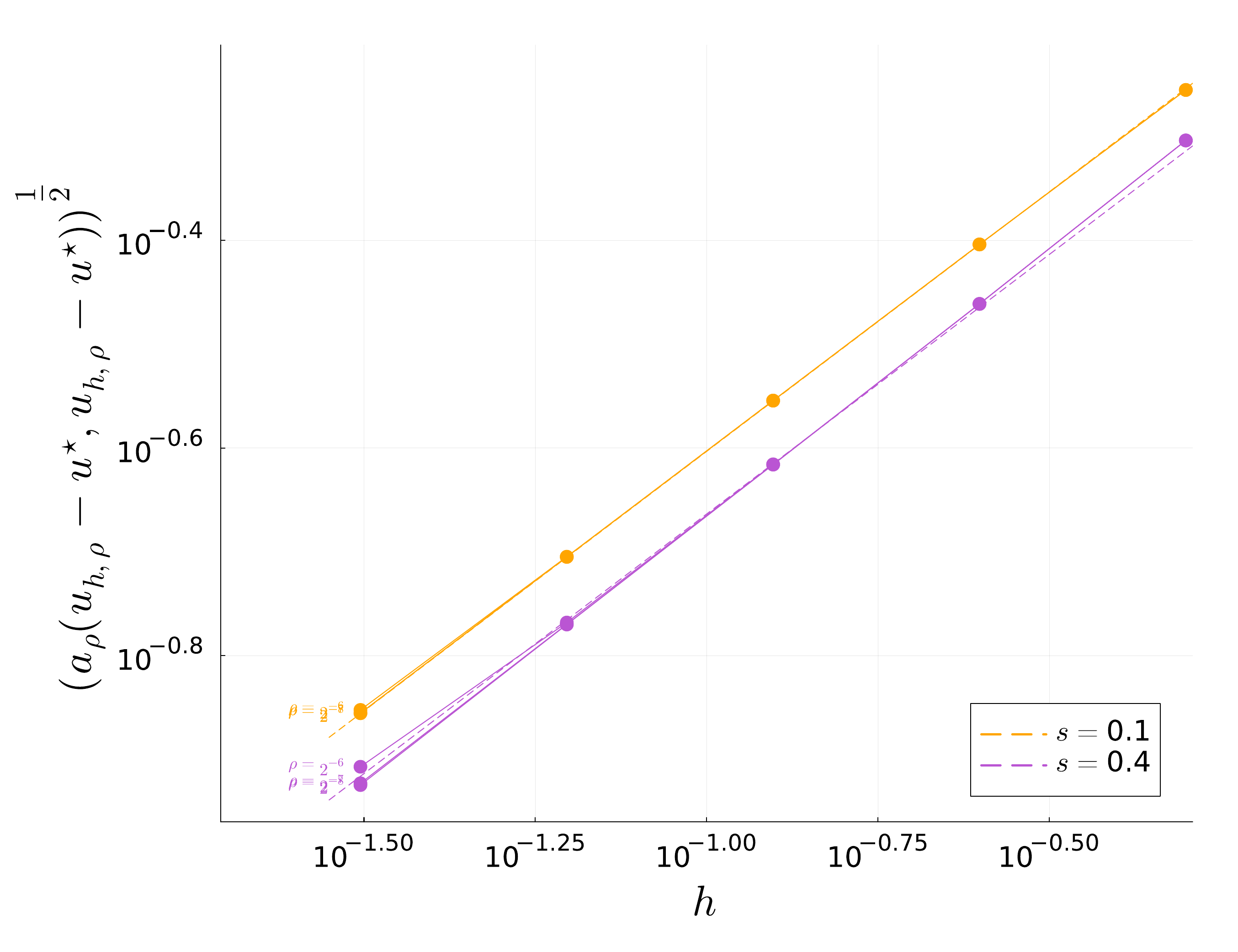}}
  \hfill
  \subfloat[Sampled energy error, dashed lines: $Ch^{1/2}$.\label{fig:convergence_h_rho_onedimension_Hs_2}]{%
    \includegraphics[width=0.48\textwidth]{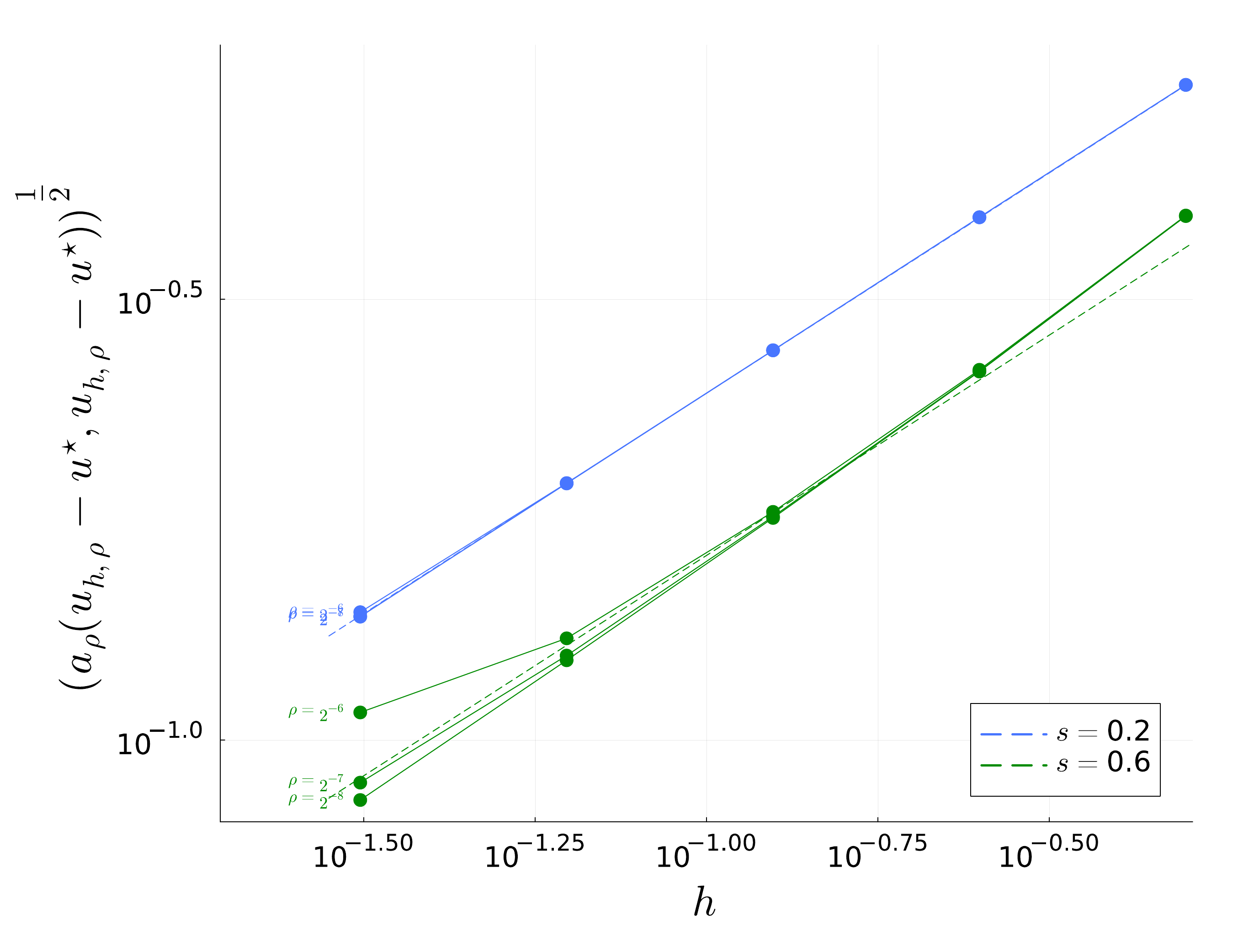}}
  \caption{
    FEM computational errors and dependence on mesh size $h$ and quadrature parameter $\rho$. The simulations were performed for different fractional orders $s$. The computational domain is $\Omega=(-1,1)$, quadrature points are equally spaced for different values of $\rho=2^{-6},2^{-7},2^{-8}$. The $L^2$ errors and the sampled energy errors for $s=0.7, 0.8$ are shown in Figures~\ref{fig:FEM_L2_errors} and~\ref{fig:FEM convergence h rho onedimension bad s regime} of the supplementary material.
  }
  \label{fig:FEM_convergence_h_rho_onedimension}
\end{figure}

\begin{figure}[tp]
  \centering
  \includegraphics[width=0.48\textwidth]{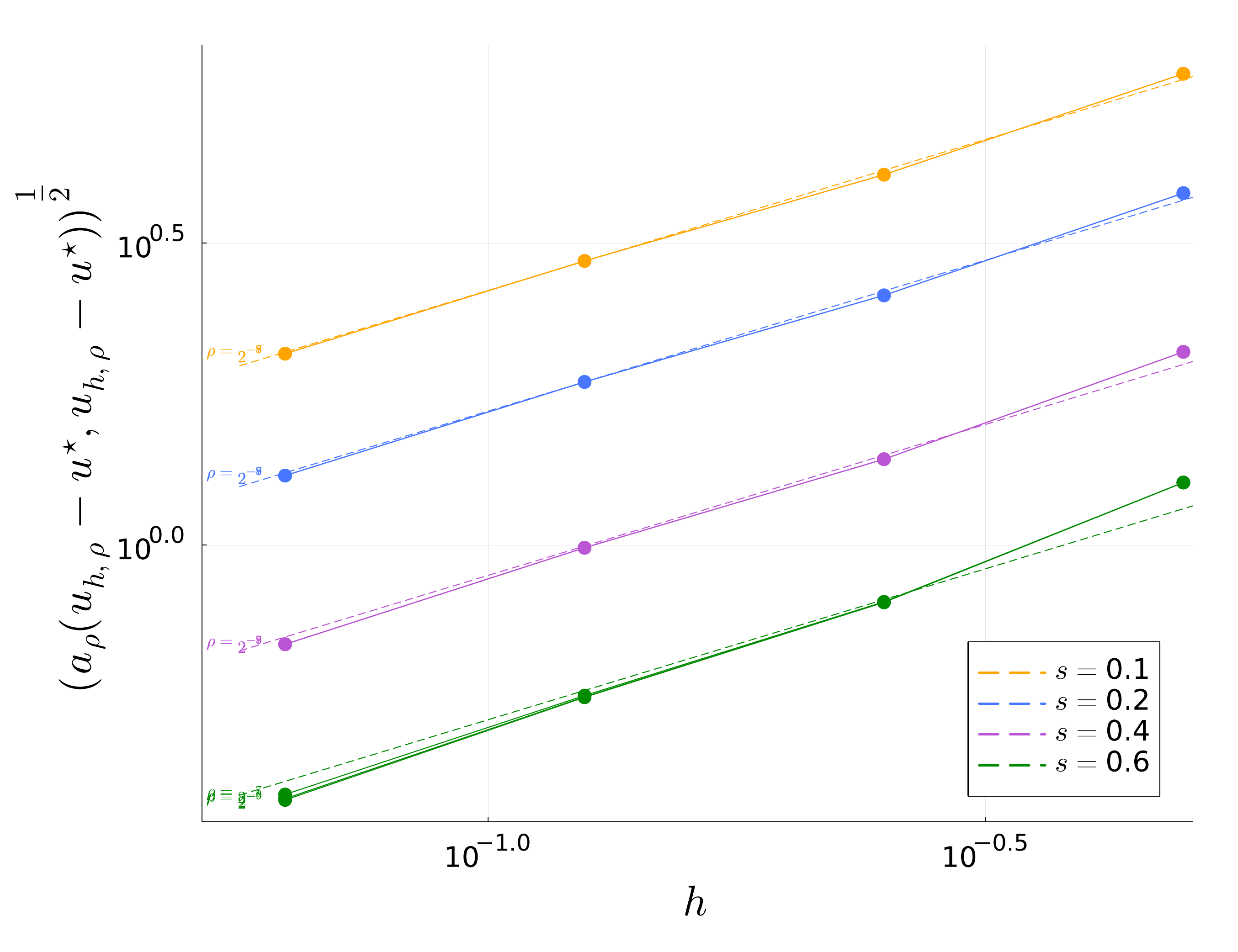}
  \caption{
    FEM computational errors and dependence on mesh size $h$ and quadrature parameter $\rho$. The simulations were performed for different fractional orders $s$. The computational domain is the inscribed polygon $P_h\subset B_1(0)$, quadrature points are equally spaced for different values of $\rho= 2^{-7}, 2^{-8}, 2^{-9}$. The value of $\varepsilon$ is set to $\rho$ and $R=+\infty$. Sampled energy error, dashed lines: $Ch^{1/2}$. The $L^2$ errors and the sampled energy errors for $s=0.7, 0.8$ are shown in Figures~\ref{fig:FEM_L2_errors} and~\ref{fig:FEM convergence h rho twodimensions bad s regime} of the supplementary material.
  }
  \label{fig:FEM convergence h rho two dimensions}
\end{figure}

In Figure \ref{fig:FEM_convergence_h_rho_onedimension} and Figure \ref{fig:FEM convergence h rho two dimensions} we illustrate the convergence of $u_{h,\rho}$ to $u^\ast$ respectively in one and two dimension. For $f=1$, we expect the energy error to decay like $h^{1/2}$, and letting $\varepsilon\to0$ in \eqref{eq: convergence L2 for FEM} gives the $L^2$ rate $h^{\min(1/2+s,1)}$. For small $\rho$, the 1D curves approach these slopes, in agreement with earlier FEM computations in \cite{Borthagaray2017,Acosta2017784}. The $L^2$ errors are shown in Figure~\ref{fig:FEM_L2_errors} of the supplementary material. The sampled energy errors for the higher orders $s=0.7, 0.8$ are shown in Figures~\ref{fig:FEM convergence h rho onedimension bad s regime} and~\ref{fig:FEM convergence h rho twodimensions bad s regime} of the supplementary material.
For each $s$ we show the refinement in $h$ for different fixed values of $\rho$.
For $\rho$ fixed the numerical error stagnates as $h \to 0$.
This is most visible for the higher orders $s=0.7, 0.8$ in Figures~\ref{fig:FEM convergence h rho onedimension bad s regime} and~\ref{fig:FEM convergence h rho twodimensions bad s regime} of the supplementary material. Since the $L^2$ error converges at a higher rate, its stagnation is even more apparent: in one dimension it is already visible for $s=0.6$ in Figure~\ref{fig:convergence_h_rho_onedimension_L2} of the supplementary material.

In 2D, the FEM mesh covers a polygon inscribed in the disk, so the plotted error also includes the error from approximating the domain.

\begin{figure}[tp]
  \centering
  \subfloat[Sampled energy error, dashed lines: $Ch^{2-s}$.\label{fig:convergence h rho onedimension Hs 1}]{%
    \includegraphics[width=0.48\textwidth]{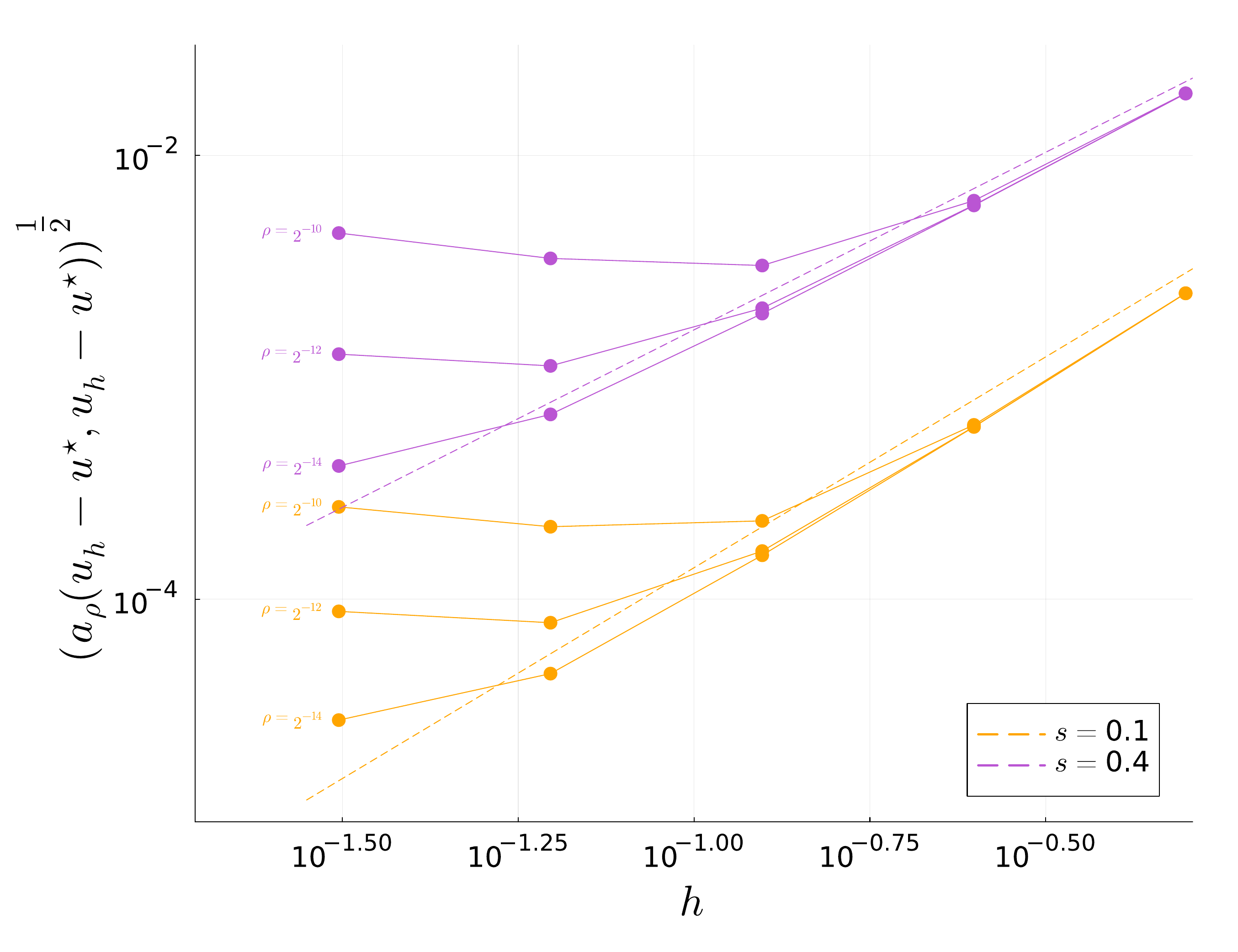}}
  \hfill
  \subfloat[Sampled energy error, dashed lines: $Ch^{2-s}$.\label{fig:convergence h rho onedimension Hs 2}]{%
    \includegraphics[width=0.48\textwidth]{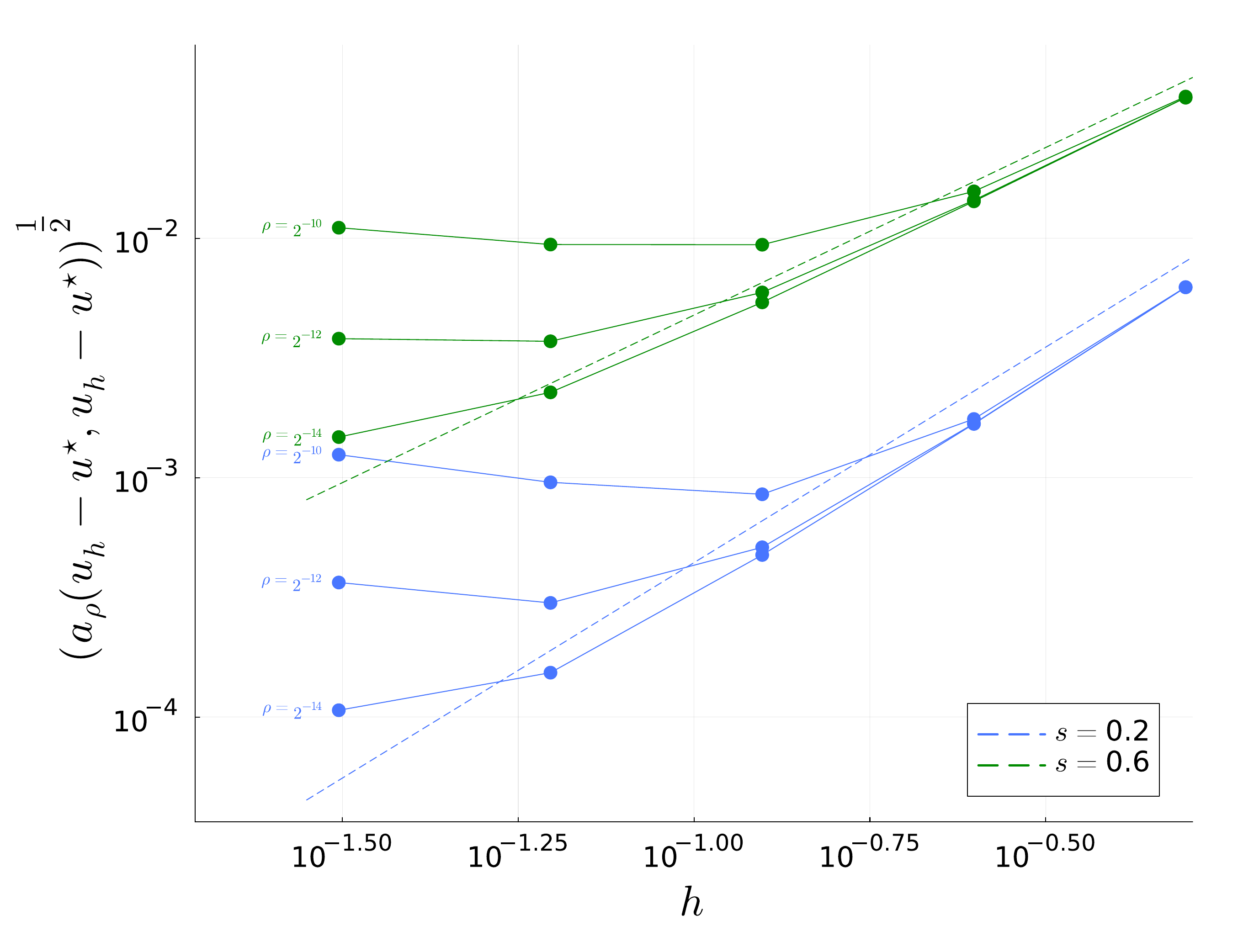}}
  \caption{
    WFEM computational errors and dependence on mesh size $h$ and quadrature parameter $\rho$ in dimension $d=1$. The simulations were performed for different fractional orders $s$. The computational domain is $\Omega = (-1,1)$, $\Omega_h = \Omega$. Quadrature points are equally spaced for different values of $\rho= 2^{-10}, 2^{-12}, 2^{-14}$. The value of $\varepsilon$ is set to $\rho$ and $R=+\infty$. The $L^2$ errors and the sampled energy errors for $s=0.7, 0.8$ are shown in Figures~\ref{fig:WFEM_L2_errors} and~\ref{fig:WFEM convergence h rho onedimension bad s regime} of the supplementary material.
  }
  \label{fig:WFEM convergence h rho onedimension}
\end{figure}

\begin{figure}[tp]
  \centering
  \subfloat[Sampled energy error, dashed lines: $Ch^{2-s}$.\label{fig:WFEM convergence h rho two dimensions Hs 1}]{%
    \includegraphics[width=0.48\textwidth]{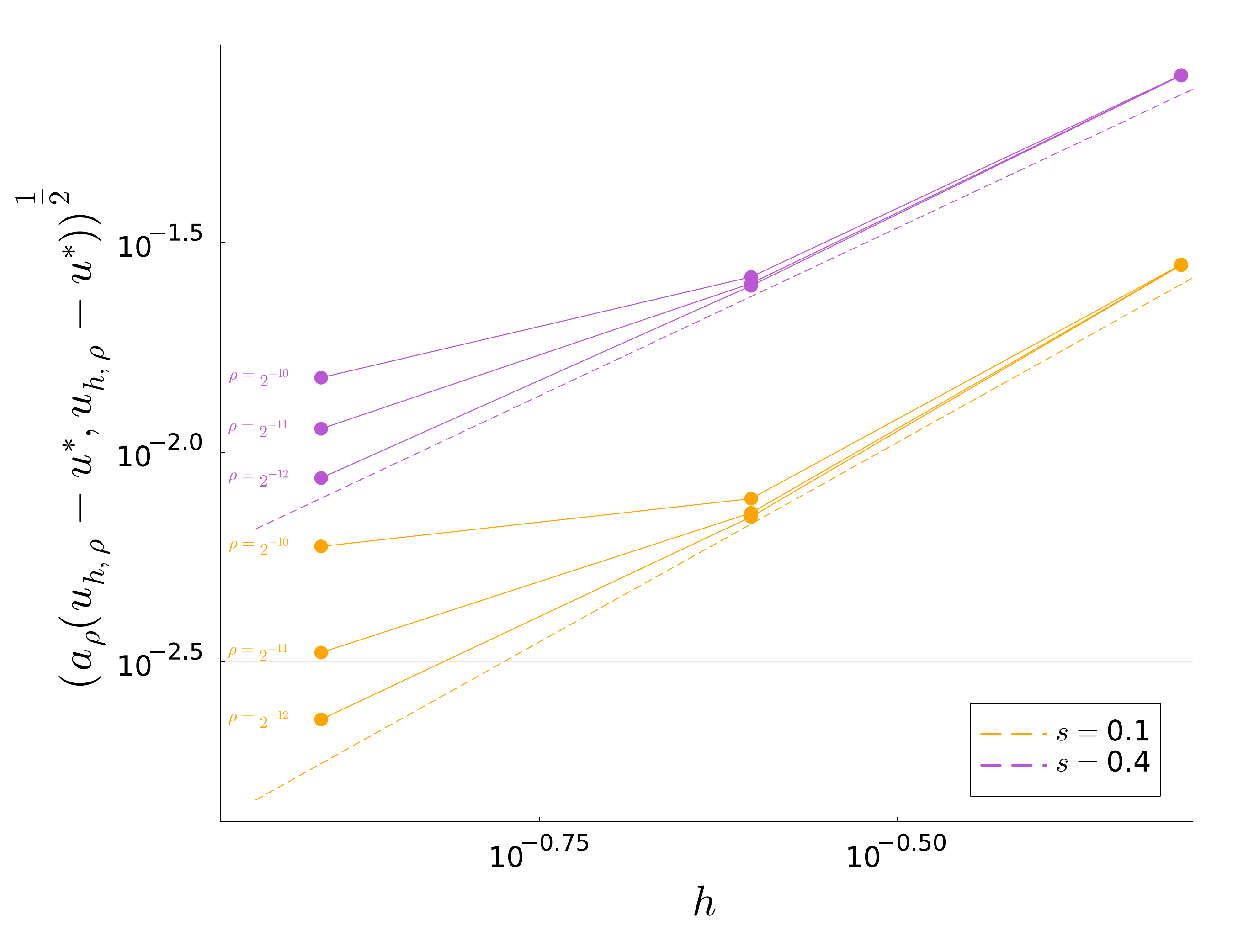}}
  \hfill
  \subfloat[Sampled energy error, dashed lines: $Ch^{2-s}$.\label{fig:WFEM convergence h rho two dimensions Hs 2}]{%
    \includegraphics[width=0.48\textwidth]{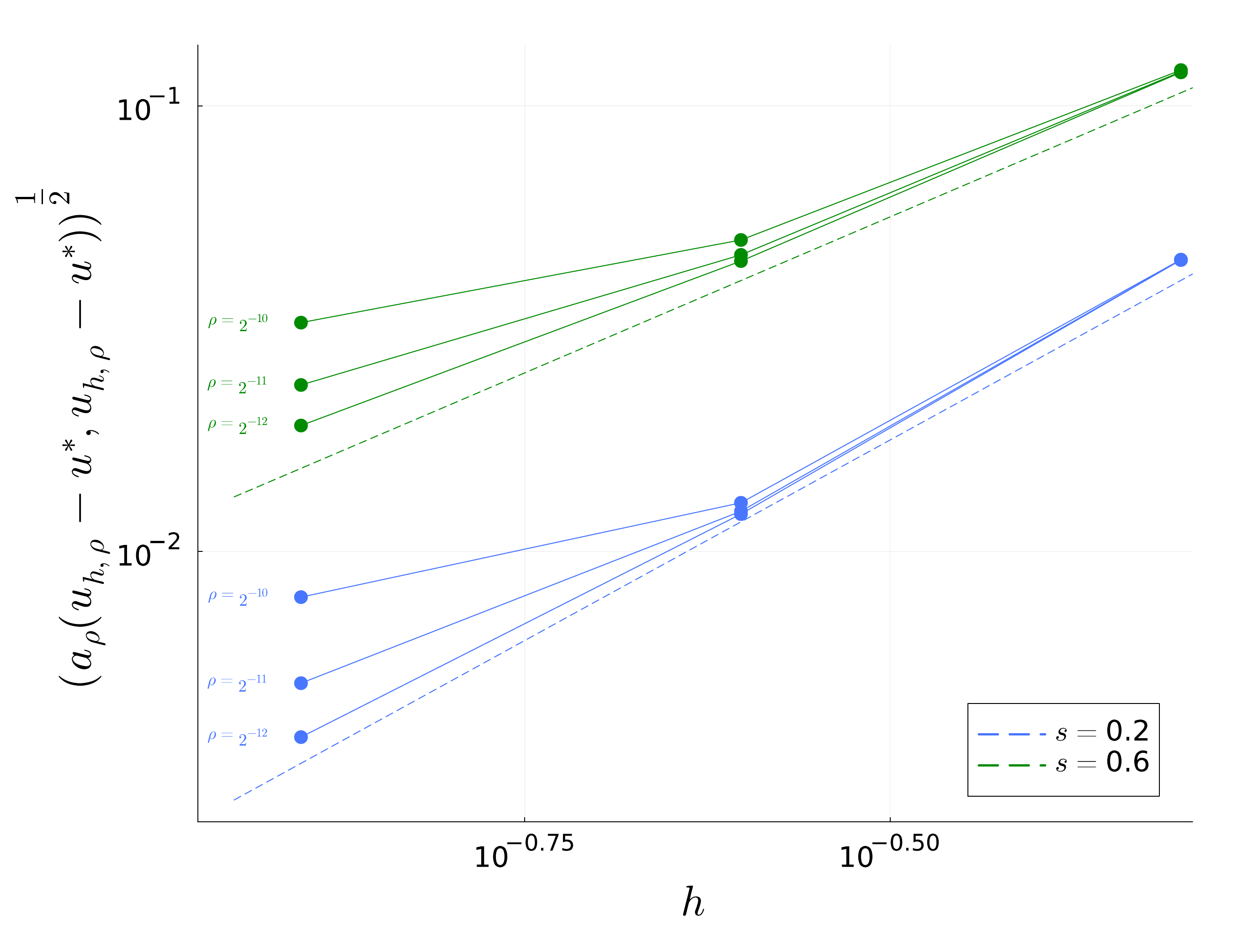}}
  \caption{
    WFEM computational errors and dependence on mesh size $h$ and quadrature parameter $\rho$ in dimension $d=2$. The simulations were performed for different fractional orders $s$. The computational domain is $\Omega = B_1(0) \subset \mathbb{R}^2$, and the mesh consists of the triangles of a uniform mesh of $(-1,1)^2$ that meet $\Omega$. $\Omega_h$ is the interior of their union. Quadrature points are equally spaced for different values of $\rho=2^{-10}, 2^{-11}, 2^{-12}$. The $L^2$ errors and the sampled energy errors for $s=0.7, 0.8$ are shown in Figures~\ref{fig:WFEM_L2_errors} and~\ref{fig:WFEM convergence h rho two dimensions bad s regime} of the supplementary material.
  }
  \label{fig:WFEM convergence h rho two dimensions}
\end{figure}

In Figure \ref{fig:WFEM convergence h rho onedimension} and Figure \ref{fig:WFEM convergence h rho two dimensions} we report the convergence in $h$ for WFEM. In both dimensions, we take $f=1$ on the unit ball and the weight $\delta(x)=(1-|x|^4)_+$. By \eqref{eq:wFEM rate u - uh}, we expect the energy error to decay like $h^{2-s}$. The $L^2$ errors are shown in Figure~\ref{fig:WFEM_L2_errors} of the supplementary material. The sampled energy errors for $s=0.7, 0.8$ are shown in Figures~\ref{fig:WFEM convergence h rho onedimension bad s regime} and~\ref{fig:WFEM convergence h rho two dimensions bad s regime} of the supplementary material.

For a given $h$, WFEM needs a finer quadrature than FEM to show the predicted rate. For small $\rho$, the sampled energy errors of WFEM are almost four orders of magnitude smaller than those of FEM in one dimension, and three in two dimensions, for the same $h$ and $s$.
Moreover, the advantage is particularly relevant for the smaller values of $s$.
In 2D the entries $B_i=\int_\Omega f\phi_i\dx$ are approximated by a quadrature on a uniform grid of fixed spacing $2^{-7}$, which is not refined together with $\rho$ (see \Cref{rem:rhs quadrature}). Moreover, the elements cut by the boundary of the disk can violate the condition $r_h\ge ch$ used after \eqref{eq: norm equivalence constant WFEM}.

As a last comment, we highlight that decreases $\rho$ increases the computational time, but not the storage size needed of the stiffness matrix, whereas decreasing $h$ increases both.
In this paper we do not make a detailed study of the computational cost of either method, and therefore we cannot give a definitive answer to which method is faster for the same computational cost.

%% file: content/final-comments.tex
\section{Extensions and open problems}\label{sec:extensions}
\paragraph{Improving the choice of spaces $X$} Notice in our estimates the more restrictive is $X$, the better consistency $\omega_{a,X}$, but worse embedding constant $\mathsf E_h$.
In the piece-wise linear setting in dimension one, it might be possible to use $X = W^{1,2}_0(\Omega)$ instead of $W^{1,\infty}_0(\Omega)$.

\paragraph{Discretizations using alternative representations of $a$} We could also write $a(u,v)$ using the heat kernel as
\[
  a(u,v) = \frac{1}{\Gamma(-s)} \int_0^\infty (e^{t \Delta_{\Rd}}u - u, v)_{L^2(\mathbb R^d)} \frac{dt}{t^{1+s}}.
\]
Given that $e^{t \Delta_{R^d}} u$ is given by $K_t * u$ we could write an alternative $a_\rho$ by doing a time-quadrature of this formula, and an approximation of the convolution.

Another interesting energy comes from the writing
\[
  a(u,v) = \int_\Rd (-\Delta)^{s/2} u (x) (-\Delta)^{s/2} v(x) dx.
\]
In that case we can use the approximations of the $\frac s 2$ fractional Laplacians to estimate each error.

\paragraph{Higher order basis} Our unweighted test functions belong to $W^{1,\infty}$. For higher order bases with zero extensions in $W^{2,\infty}(\Rd)$, it can be beneficial to write the energy as
\[
  a(u,v) = \int_\Rd u (x) (-\Delta)^{s} v(x) dx.
\]
and use consistency errors of $(-\Delta)^s$.

\paragraph{Comparison with other quadratures} It would be interesting to compare computational time vs convergence error with the other schemes available in the literature.

%% file: content/supplementary-content.tex
\subimport{content}{strang-proof.tex}

\subimport{content}{Lipschitz-domains-simplified.tex}
\subimport{content}{WFEM-constant.tex}

\subimport{content}{experiments-supplement.tex}

%% file: content/strang-proof.tex
\section{Proof of \texorpdfstring{\Cref{\articleprefix lem:strang}}{Lemma \ref{\articleprefix lem:strang}} and \texorpdfstring{\Cref{\articleprefix cor:strang}}{Corollary \ref{\articleprefix cor:strang}}}
\newcommand{\whr}{w_{h,\rho}}
\label{sec:strang proof}
\begin{proof}[Proof \Cref{\articleprefix lem:strang}]
  First, let us show the existence of $u_{h,\rho}$. Notice that, for any $v_h \in V_h$ we have that
  \begin{align*}
    a_\rho(v_h,v_h) & = a(v_h,v_h) - a(v_h,v_h) + a_\rho(v_h,v_h) \ge \alpha^*\|v_h\|_V^2 - \omega_{a,X} (\rho) \|v_h\|_X^2 \\
                    & \ge (\alpha^* - \omega_{a,X}(\rho) \mathsf E_h^2 ) \|v_h\|_V^2.
  \end{align*}
  Since $V_h$ is finite dimensional, the problem \eqref{\articleprefix eq:main_prob_FEM_Quad} has exactly one solution.

  Let $v_h \in V_h$ be fixed and let $\whr = u_{h,\rho} - v_h$.
  By triangle inequality, we have that
  \begin{align*}
    \| u - u_{h,\rho} \|_V \leq \| u - v_h \|_V + \|  \whr \|_V
  \end{align*}
  and by coercivity \eqref{\articleprefix hyp:a coercive and continuous} of $a(\cdot, \cdot)$,
  \begin{align*}
    \alpha^\ast \| \whr \|^2_V & \leq  a(\whr, \whr)
    = a_\rho(\whr, \whr)
    + \tau(h,\rho),
  \end{align*}
  where $\tau(h,\rho) = a(\whr, \whr) - a_\rho(\whr, \whr)$ is the consistency term.
  Then, we use the consistency assumption \eqref{\articleprefix eq: continuity a a_rho} and the norm-equivalence constant \eqref{\articleprefix eq:normeq} to get
  \begin{align*}
    \alpha^\ast \| \whr \|^2_V
     & \leq  a_\rho(u_{h,\rho}, \whr) -  a_\rho(v_h, \whr)  + {\omega_{a,X}(\rho)}  \| \whr \|_{X}^2
    \\
     & \leq b(\whr) -  a_\rho(v_h, \whr)  + {\omega_{a,X}(\rho)} \mathsf E_h^2 \| \whr \|_{V}^2
    \\
     & =  a(u, \whr) -  a_\rho(v_h, \whr)  + {\omega_{a,X}(\rho)}\mathsf E_h^2 \| \whr \|_{V}^2
    \\
     & =  a(u-v_h, \whr) + \left( a(v_h, \whr)  -  a_\rho(v_h, \whr)\right)  + {\omega_{a,X}(\rho)} \mathsf E_h^2  \| \whr \|_V^2.
  \end{align*}
  Hence, by continuity \eqref{\articleprefix hyp:a coercive and continuous} of $a(\cdot , \cdot)$,
  \begin{equation*}
    a(u - v_h, \whr) \leq  M \| u - v_h \|_V \| \whr \|_V.
  \end{equation*}
  It also holds that
  \begin{equation*}
    \| \whr \|_V \leq \| u - v_h \|_V + \| u - u_{h,\rho} \|_V.
  \end{equation*}
  If $\whr=0$, then $u_{h,\rho}=v_h$ and the estimate before taking the infimum in \eqref{\articleprefix eq:StrangEstim1} follows directly. Otherwise $\|\whr\|_V>0$.
  Combining the inequalities together and dividing by $\| \whr \|_V$, we have
  \begin{equation*}
    \begin{aligned}
      \| u-u_{h, \rho}  \|_V
       & \leq \left( 1 + \frac{M}{\alpha^\ast} \right) \| u - v_h\|_V + \frac{1}{\alpha^\ast} \frac{|a(v_h, \whr) - a_\rho(v_h, \whr)|}{\| \whr \|_{V}}
      \\
       & \qquad + \frac{\omega_{a,X}(\rho)}{\alpha^\ast} \mathsf E_h^2 \| u - v_h \|_{V} + \frac{\omega_{a,X}(\rho)}{\alpha^\ast} \mathsf E_h^2 \| u - u_{h,\rho} \|_V.
    \end{aligned}
  \end{equation*}
  Therefore,
  \begin{equation} \label{eq: strang proof}
    \begin{aligned}
      \Big(1 - \mathsf E_h^2 \frac{\omega_{a,X}(\rho)}{\alpha^\ast}\Big)
      \| u - u_{h,\rho} \|_V
       & \leq \left( 1 + \frac{M}{\alpha^\ast} + \mathsf E_h^2 \frac{\omega_{a,X}(\rho)}{\alpha^\ast} \right) \| u - v_h \|_V \\
       & \qquad + \frac{1}{\alpha^\ast} \frac{|a(v_h, \whr) - a_\rho(v_h, \whr)|}{\| \whr \|_{V}}.
    \end{aligned}
  \end{equation}
  From here, we use consistency \eqref{\articleprefix eq: continuity a a_rho} and the norm-equivalence constant \eqref{\articleprefix eq:normeq} to bound
  \begin{align*}
    \frac{|a(v_h, \whr) - a_\rho(v_h, \whr)|}{\| \whr \|_{V}} & \leq {\omega_{a,X}(\rho)} \| v_h  \|_X \frac{\| \whr \|_X}{\| \whr \|_V}                            \\
                                                              & \leq {\omega_{a,X}(\rho)}\mathsf E_h^2 \| v_h\|_{V}                                                 \\
                                                              & \leq {\omega_{a,X}(\rho)}\mathsf E_h^2 \| u-v_h\|_{V}+{\omega_{a,X}(\rho)}\mathsf E_h^2 \| u\|_{V},
  \end{align*}
  and the result follows from \eqref{eq: strang proof} by taking the infimum over $v_h \in V_h$.
\end{proof}

\begin{proof}[Proof \Cref{\articleprefix cor:strang}]
  If we take the correct scaling \eqref{\articleprefix eq:rho_h with correct scaling} in \eqref{\articleprefix eq:StrangEstim1}, a simple computation leads to \eqref{\articleprefix eq:StrangEstim2}.
\end{proof}

%% file: content/Lipschitz-domains-simplified.tex
\section{Piece-wise linear basis functions. Proof of \texorpdfstring{\Cref{\articleprefix thm:fem}}{Theorem \ref{\articleprefix thm:fem}}}

\label{sec:FEM proof}

\subsection{\texorpdfstring{$\mathsf E(V_h,V,X)$}{The inverse estimate}}

\label{sec:FEM proof constant}
Let $v_h\in V_h$. We observe that $\nabla v_h(x)$ is constant in the interior of $K$ for every $K\in\triangulation$. Let us take $K_0\in\triangulation$ such that $|\nabla v_h(x)|= \|\nabla v_h\|_{L^\infty}$ for any $x\in\operatorname{int}K_0$.
Let $B(x_0,r_0)$ be a largest ball inside $K_0$. By shape regularity and quasi-uniformity, $r_0\ge ch$.
Since $K_0$ is convex and $v_h$ is affine there we have that
\begin{align*}
  \iint_{K_0\times K_0} \frac{|v_h(x) - v_h(y)|^2 }{|x-y|^{d+2s}} \dx \dy
   & =\iint_{K_0\times K_0} \frac{|\nabla v_h(x_0) \cdot (x-y)|^2}{|x-y|^{d+2s}} \dx \dy
\end{align*}
For $x \in B(x_0,r_0/2)$, let us define the cones
\[
  \mathcal C(x,x_0) = \Big\{ y \in B(x,r_0/2) : |\nabla v_h(x_0) \cdot (x-y)| \ge 1/2 |\nabla v_h(x_0)||x-y| \Big\}.
\]
Integrating in polar coordinates we deduce that
\begin{align*}
  \int_{B(x,r_0/2)} & \frac{|v_h(x) - v_h(y)|^2 }{|x-y|^{d+2s}} \dy
  \ge \frac 1 4 |\nabla v_h(x_0)|^2
  \int_{\mathcal C(x,x_0)}
  \frac{|x-y|^2}{|x-y|^{d+2s}} \dy
  \\
                    & =
  \frac{\mathcal H^{d-1} (\{z \in \Rd: |z| = 1, |e_1 \cdot z| > \frac 1 2\})}{8(1-s)}
  |\nabla v_h(x_0)|^2
                   (r_0/2)^{2(1-s)},
\end{align*}
where $\mathcal H^{d-1}$ stands for the $d-1$ dimensional Hausdorff measure.
Therefore, we can estimate
\begin{align*}
  \iint_{K_0\times K_0} \frac{|v_h(x) - v_h(y)|^2 }{|x-y|^{d+2s}} \dx \dy
   & \ge \int_{B(x_0,r_0/2)} \int_{B(x,r_0/2)} \frac{|v_h(x) - v_h(y)|^2 }{|x-y|^{d+2s}} \dy \dx
  \\
   & \ge \frac{C}{2(1-s)} |\nabla v_h(x_0)|^2 r_0^{d+2(1-s)};
\end{align*}
here $C$ is independent of $h$. We conclude that
\begin{equation*}
  \|\nabla v_h\|_{L^\infty (\Omega)} \le C h^{-\frac d 2 - (1-s)} [v_h]_{H^s (\mathbb{R}^d) }  \qquad \forall v_h \in V_h.
\end{equation*}
Since $v_h$ vanishes on the boundary, $\|v_h\|_\infty\le\diam(\Omega)\|\nabla v_h\|_\infty$.
  This gives \eqref{\articleprefix eq: norm equivalence constant standard FEM} for the full $X$-norm.

\begin{remark}
  Notice that for functions $u$ that are piece-wise constant over $\triangulation$, the worst offender in this constant would be zero in all simplices but one, say denoted by $K$. Then the relation is precisely
  \[
    \|u\|_{L^2(\Omega)} = |K|^{\frac 1 2} \|u\|_{L^\infty} \ge c\,h^{\frac d 2} \|u\|_{L^\infty}.
  \]
  The exponent $h^{-(1-s)}$ has to do ``gaining'' one derivative.
  On each simplex $K$ that contains node $i$, the hat function $\varphi_i$
    has $|\nabla\varphi_i|=1/H_{i,K}$, where $H_{i,K}$ is the height of $K$ from node $i$ to the opposite face.
    Shape regularity and quasi-uniformity then give $\|\nabla\varphi_i\|_\infty\asymp h^{-1}$.
\end{remark}

\subsection{Approximation of the energy} \label{sec:approxEnergyLip}
We aim to provide an estimate with respect to the quadrature parameter $\rho$ for the term $|a(\cdot, \cdot) - a_\rho(\cdot, \cdot)|$ present in the main estimate \eqref{\articleprefix eq:StrangEstim1}.
Write $\varepsilon=\varepsilon_\rho$, $R=R_\rho$ and assume $0<\rho\le\varepsilon\le1/4$.
Set $M_X=\|\phi\|_X\|\psi\|_X$ for $\phi,\psi\in X$.
All constants below may depend on $d,s,\Omega$ but are independent of $\rho,\varepsilon,R$ and the lattice shift.
Let us denote
\begin{equation*}
  \Phi(x,y) \coloneqq \phi(x) - \phi(y), \qquad \Psi(x,y) \coloneqq \psi(x) - \psi(y),
\end{equation*}
and set
\begin{equation} \label{eq: function F=K Phi Psi}
  F(x,y) \coloneqq K(x,y) \Phi(x,y) \Psi(x,y), \qquad
  K(x,y)=\frac{C_{d,s}}{2|x-y|^{d+2s}}\quad \text{for } x\ne y.
\end{equation}
First take $R=\infty$ and denote this lattice form by $a_{\rho,\infty}$.
Partition $\Rd$ into cells $C_k=x_k+[-\rho/2,\rho/2)^d$ and write
$r_{k\ell}=|x_k-x_\ell|_\infty$. Each product $C_k\times C_\ell$ has measure $\rho^{2d}$.
Decomposing the different into different terms close to the diagonal and far from the diagonal we obtain
\begin{equation}\label{eq: integral decompoistion energy FEM}
  \begin{aligned}
    |a(\phi,\psi)-a_{\rho,\infty}(\phi,\psi)|
     & \le \sum_{r_{k\ell}<3\varepsilon}\iint_{C_k\times C_\ell}|F(x,y)|\dx\dy
    +\rho^{2d}\!\!\sum_{\varepsilon\le r_{k\ell}<3\varepsilon}|F(x_k,x_\ell)|  \\
     & \quad+\sum_{r_{k\ell}\ge3\varepsilon}
    \iint_{C_k\times C_\ell}|F(x,y)-F(x_k,x_\ell)|\dx\dy .
  \end{aligned}
\end{equation}
For $r_{k\ell}<3\varepsilon$, the whole cell product lies in
$|x-y|_\infty<4\varepsilon$. Since $F$ vanishes if both variables lie outside
$\Omega$, the Lipschitz bound $|F(x,y)|\le C M_X |x-y|^{-d-2s+2}$ gives
\[
  \sum_{r_{k\ell}<3\varepsilon}\iint_{C_k\times C_\ell}|F(x,y)|\dx\dy
  \le C M_X |\Omega| \int_0^{4\sqrt d\,\varepsilon} r^{1-2s}\dr
  \le C M_X \varepsilon^{2-2s}.
\]
If $F(x_k,x_\ell) \ne 0$ then either $x_k$ or $x_\ell$ lies in $\Omega$. This is at most
$C\rho^{-d}$ nodes. Each such node has at most $C(\varepsilon/\rho)^d$ neighbours
with $\varepsilon\le r_{k\ell}<3\varepsilon$, all at distances comparable to $\varepsilon$.
Hence, we can estimate
\[
  \rho^{2d}\!\!\sum_{\varepsilon\le r_{k\ell}<3\varepsilon}|F(x_k,x_\ell)|  \le C M_X \rho^{2d}\rho^{-d}(\varepsilon/\rho)^d\,\varepsilon^{-d-2s+2}
  = C M_X\varepsilon^{2-2s}.
\]
For the third term, $r_{k\ell}\ge3\varepsilon$ implies
\[
  \tfrac23 r_{k\ell}\le r_{k\ell}-\rho\le |x-y|_\infty
  \le r_{k\ell}+\rho\le\tfrac43 r_{k\ell}
  \qquad \text{for all }(x,y)\in C_k\times C_\ell.
\]
We have $|\nabla_x K(x,y)| \le C |x-y|^{-d-2s-1}$ and we can estimate $|\Phi(x,y)| \le \|\nabla \phi\|_{L^\infty}|x-y|$ or $|\Phi(x,y)| \le 2\|\phi\|_{L^\infty}$, and the same for $\Psi$.
The product rule then gives, almost everywhere off the diagonal,
\[
  |\nabla_{(x,y)} F(x,y)|\le C M_X g(|x-y|_\infty),\qquad
  g(r)=\min\{r^{-d-2s+1},r^{-d-2s}\},\quad r>0 .
\]
On each of these separated, convex cell products $g(|x-y|_\infty)$ is comparable to
$g(r_{k\ell})$. Consequently the Lipschitz bound there gives
\[
  |F(x,y)-F(x_k,x_\ell)|\le C M_X\rho\,g(|x-y|_\infty).
\]
Only pairs $C_k \times C_\ell$ with at least one cell intersecting $\Omega$ contribute. By symmetry we may
sum over the cells $C_k$ intersects $\Omega$ and multiply by two.
Their union lies in $Q_{R_\Omega+1}$, and $|x-y|_\infty\ge2\varepsilon$ on the retained far cells.
Integration in the radial variable $r=|x-y|_\infty$ therefore bounds the third term by
\begin{align*}
  \iint_{C_k\times C_\ell}|F(x,y)-F(x_k,x_\ell)|\dx\dy & \le C M_X\rho\left(\int_{\varepsilon}^1 r^{-2s}\dr+\int_1^\infty r^{-1-2s}\dr\right)
  \\
                                                       & =C M_X\rho\left(J_s(\varepsilon)+\frac{1}{2s}\right),
\end{align*}
where
\[
  J_s(\varepsilon)=
  \begin{cases}
    (1-\varepsilon^{1-2s})/(1-2s), & s\ne\tfrac12, \\
    \log(1/\varepsilon),           & s=\tfrac12.
  \end{cases}
\]
For $2R_\Omega\le R<\infty$, each omitted $(x_k, x_\ell)$ has a node in $\Omega$ and the
other outside $Q_R$, so $r_{k\ell}\ge R/2$. For a fixed node, the shell
$2^j R/2\le r_{k\ell}<2^{j+1}R/2$ contains at most $C(2^jR/\rho)^d$ nodes.
Summing the kernel over $j\ge0$ and the $O(\rho^{-d})$ nodes in $\Omega$ yields
\begin{equation}\label{eq: fem decay tails}
  |a_{\rho,\infty}(\phi,\psi)-a_\rho(\phi,\psi)|
  \le C M_X \sum_{j\ge0}(2^j R)^{-2s}
  \le C M_X R^{-2s}.
\end{equation}
Combining the three cell estimates and the tail bound gives
\begin{equation}
  \label{eq:a-arho piece-wise linear in R eps and rho}
  |a(\phi,\psi)-a_\rho(\phi,\psi)|
  \le C M_X\bigl(R^{-2s}+\varepsilon^{2-2s}
  +\rho[1+J_s(\varepsilon)]\bigr).
\end{equation}
With \eqref{\articleprefix eq:optimalvalFEM}, $R^{-2s}\le\rho^{2-2s}$ and $\varepsilon=\rho$.
The formula for $J_s$ now gives all three rates in \eqref{\articleprefix eq: quadrature error standard FEM}.

%% file: content/WFEM-constant.tex
\section{\texorpdfstring{$\mathsf E(\dreg^s \plinear{\triangulation}, V, \dreg^s W^{1,\infty})$}{E(delta\textasciicircum s PL(T\textunderscore h), V, delta\textasciicircum s W\textasciicircum(1,infty))}}
\label{sec:WFEM constant}
Let $v_h \in V_h$. Then $v_h = \delta^s w_h$ with $w_h \in \plinear{\triangulation}$.
The exterior cone condition for the bounded Lipschitz domain $\Omega$ gives
\[
  \int_{\Rd\setminus\Omega}\frac{\dy}{|x-y|^{d+2s}}
  \ge c\,d_\Omega(x)^{-2s}, \qquad x\in\Omega.
\]
Since $v_h$ is extended by zero outside $\Omega$ and $\delta\asymp d_\Omega$, it follows that
\begin{equation}
  \label{eq:WFEM weighted L2 control}
  [v_h]_{H^s(\Rd)}^2
  \ge 2\int_\Omega |v_h(x)|^2
  \int_{\Rd\setminus\Omega}\frac{\dy}{|x-y|^{d+2s}}\dx
  \ge c\|w_h\|_{L^2(\Omega)}^2.
\end{equation}
On each $K$, choose $x_K\in K\cap\Omega$ with
$\dist(x_{K},\partial(K\cap\Omega))>r_{K}/2$.
Then $B_{K}=B(x_{K},r_{K}/4)\subset K\cap\Omega$, and \eqref{\articleprefix as:delta} gives
$\delta\ge c r_{K}$ on $B_{K}$.
Scaling the affine polynomial $w_h|_{K}$ to the unit ball gives the separate estimates
\begin{align*}
  |w_h(x_{K})|
   & \le C r_{K}^{-d/2}\|w_h\|_{L^2(B_{K})}, \\
  |\nabla(w_h|_{K})|
   & \le C r_{K}^{s-1-d/2}
  \left(\iint_{B_{K}\times B_{K}}
  \frac{|w_h(x)-w_h(y)|^2}{|x-y|^{d+2s}}\dx\dy\right)^{1/2}.
\end{align*}
The Lipschitz bound on $\delta$ and its positive lower bound on $B_{K}$ imply
\[
  \frac{|\delta(x)^s-\delta(y)^s|}{\delta(x)^s}
  \le C r_{K}^{-1}|x-y|,
  \qquad x,y\in B_{K}.
\]
Writing
\[
  w_h(x)-w_h(y)
  =\frac{v_h(x)-v_h(y)}{\delta(x)^s}
  +\frac{\delta(y)^s-\delta(x)^s}{\delta(x)^s}w_h(y)
\]
and using $\int_{B_{K}}|x-y|^{2-d-2s}\dx\le C r_{K}^{2-2s}$, we obtain
\begin{align*}
   & \left(\iint_{B_{K}\times B_{K}}
  \frac{|w_h(x)-w_h(y)|^2}{|x-y|^{d+2s}}\dx\dy\right)^{1/2} \\
   & \qquad\le C r_{K}^{-s}
  \left[
    \left(\iint_{B_{K}\times B_{K}}
    \frac{|v_h(x)-v_h(y)|^2}{|x-y|^{d+2s}}\dx\dy\right)^{1/2}
    +\|w_h\|_{L^2(B_{K})}\right].
\end{align*}
Thus \eqref{eq:WFEM weighted L2 control} yields
\[
  |w_h(x_{K})|
  +r_{K}|\nabla(w_h|_{K})|
  \le C r_{K}^{-d/2}[v_h]_{H^s(\Rd)}.
\]
Since $\diam K\le c_2 h$, $|w_h|$ on $K$ is bounded by
$|w_h(x_{K})|+c_2 h|\nabla(w_h|_{K})|$. Using $h\le1$ and $r_{K}\le c_2 h$ gives
\[
  \|w_h\|_{W^{1,\infty}(K)}
  \le C r_{K}^{-1-d/2}[v_h]_{H^s(\Rd)}.
\]
Taking the maximum over active elements, we obtain
\[
  \|v_h\|_X
  \le C r_h^{-1-d/2}[v_h]_{H^s(\Rd)}.
\]
This proves \eqref{\articleprefix eq: norm equivalence constant WFEM}.

%% file: content/experiments-supplement.tex
\section{\texorpdfstring{Additional numerical results}{Additional numerical results}}
\label{sec:experiments supplement}
\begin{figure}[bp]
  \centering
  \subfloat[$d=1$\\ $L^2(\Omega)$ error, dashed lines: $Ch^{\min(\frac{1}{2}+s,1)}$.\label{fig:convergence_h_rho_onedimension_L2}]{%
    \includegraphics[width=0.48\textwidth]{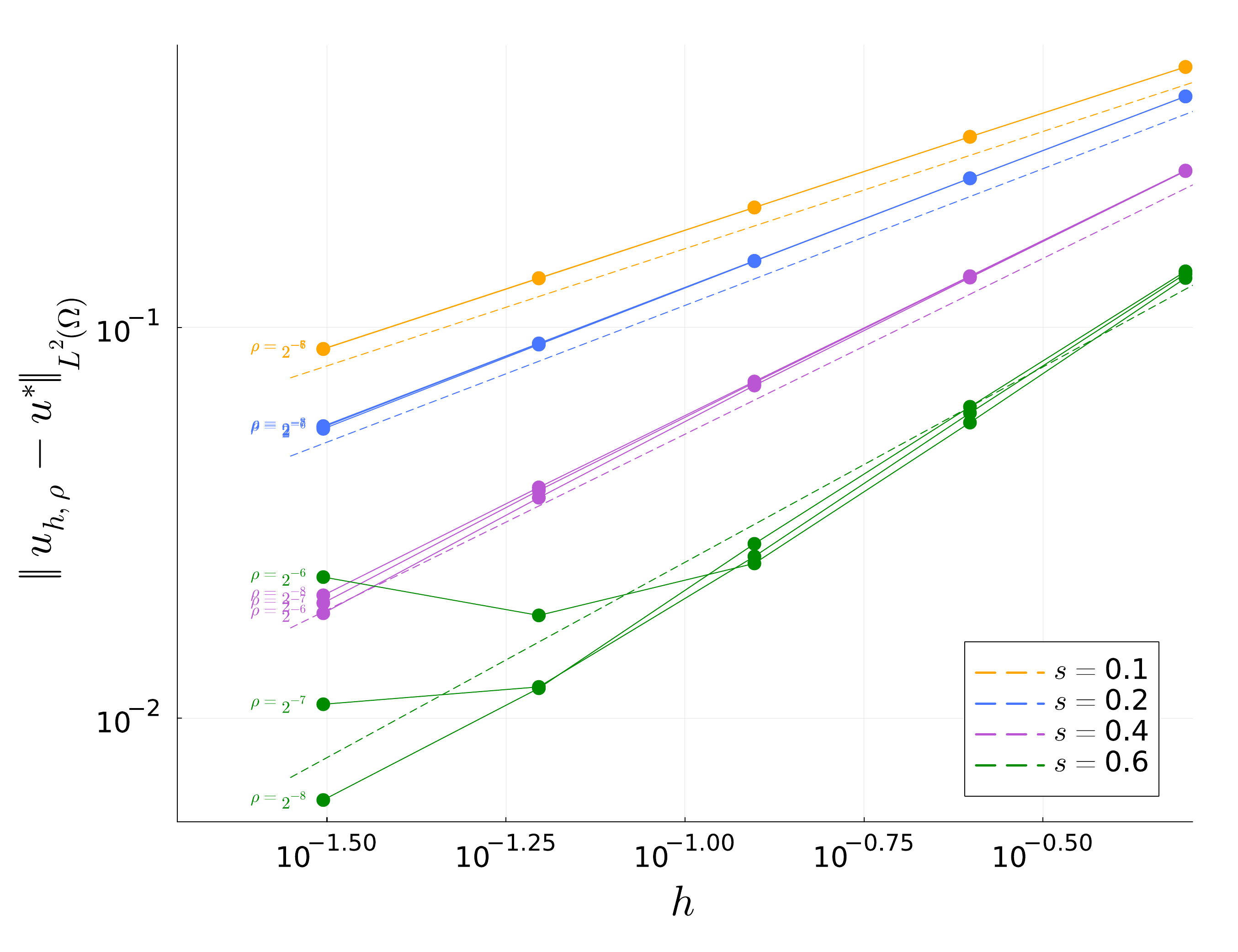}}
  \hfill
  \subfloat[$d=2$\\ $L^2(\Omega)$ error, dashed lines: $Ch^{\min(\frac{1}{2} + s, 1)}$.]{%
    \includegraphics[width=0.48\textwidth]{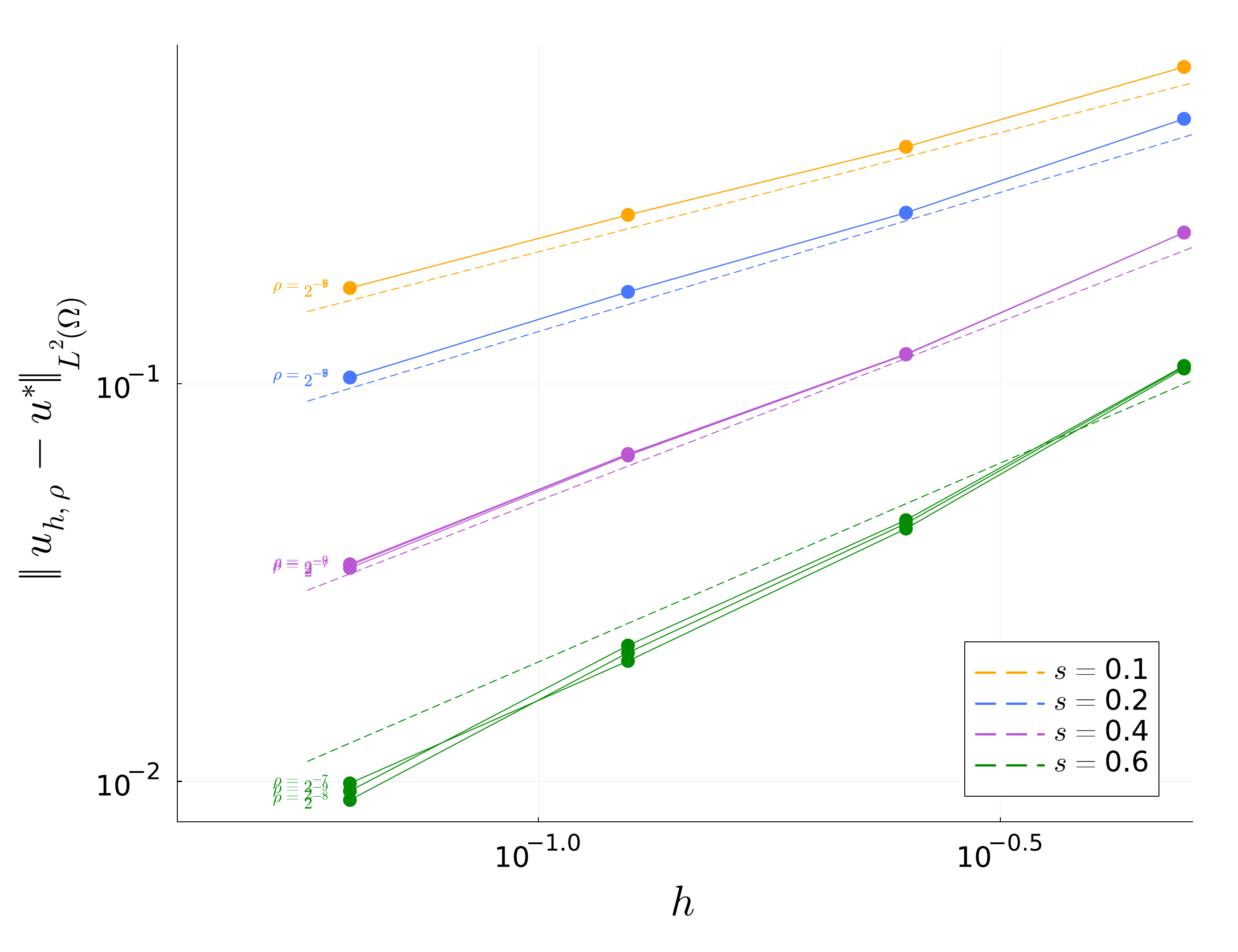}}
  \caption{FEM $L^2$ errors for the experiments of Figures~\ref{\articleprefix fig:FEM_convergence_h_rho_onedimension} ($d=1$) and~\ref{\articleprefix fig:FEM convergence h rho two dimensions} ($d=2$).}
  \label{fig:FEM_L2_errors}
\end{figure}

\begin{figure}[tp]
  \centering
  \subfloat[$L^2(-1,1)$ error, dashed lines: $Ch^{2}$.\label{fig:convergence h rho onedimension L2 1}]{%
    \includegraphics[width=0.48\textwidth]{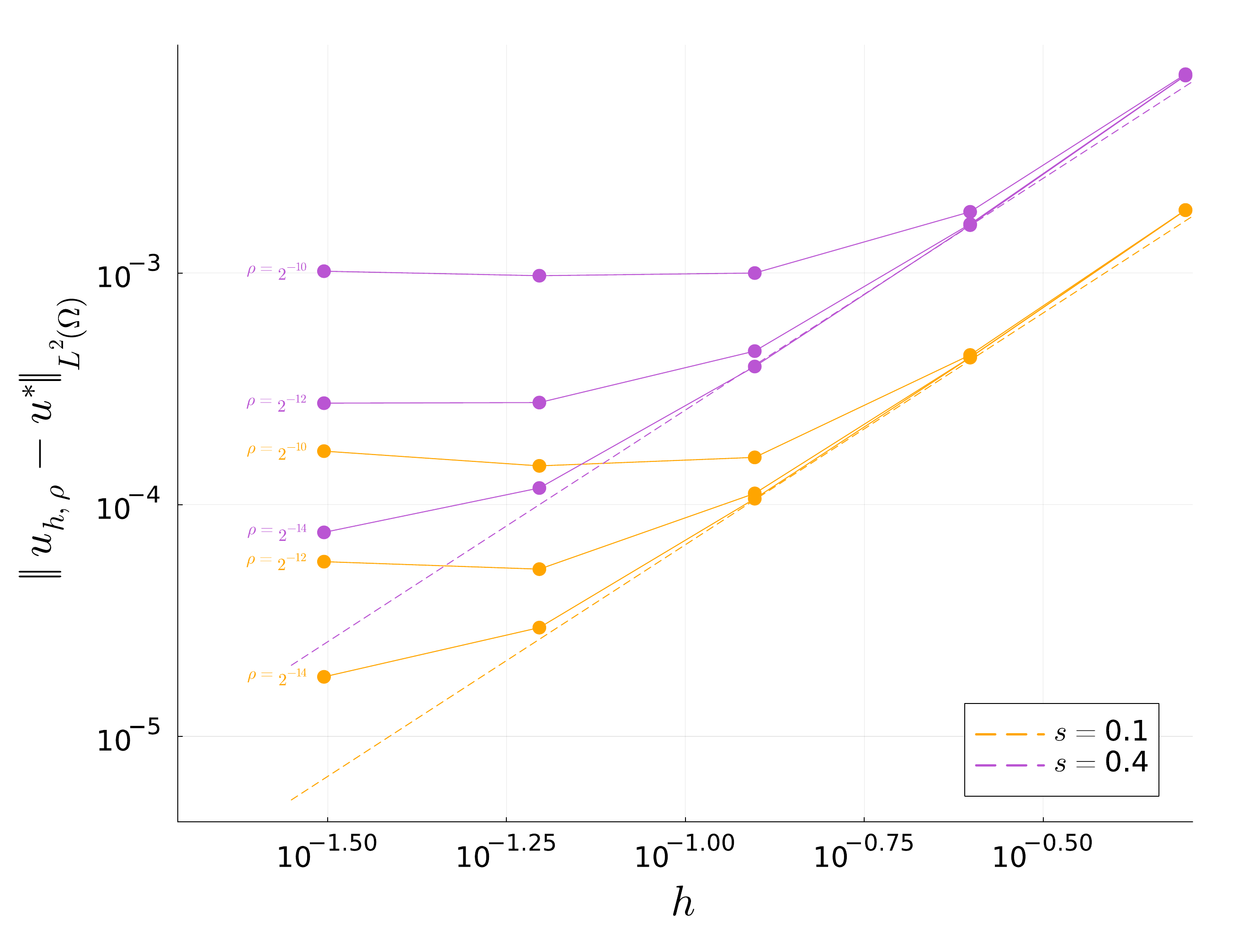}}
  \hfill
  \subfloat[$L^2(-1,1)$ error, dashed lines: $Ch^{2}$.\label{fig:convergence h rho onedimension L2 2}]{%
    \includegraphics[width=0.48\textwidth]{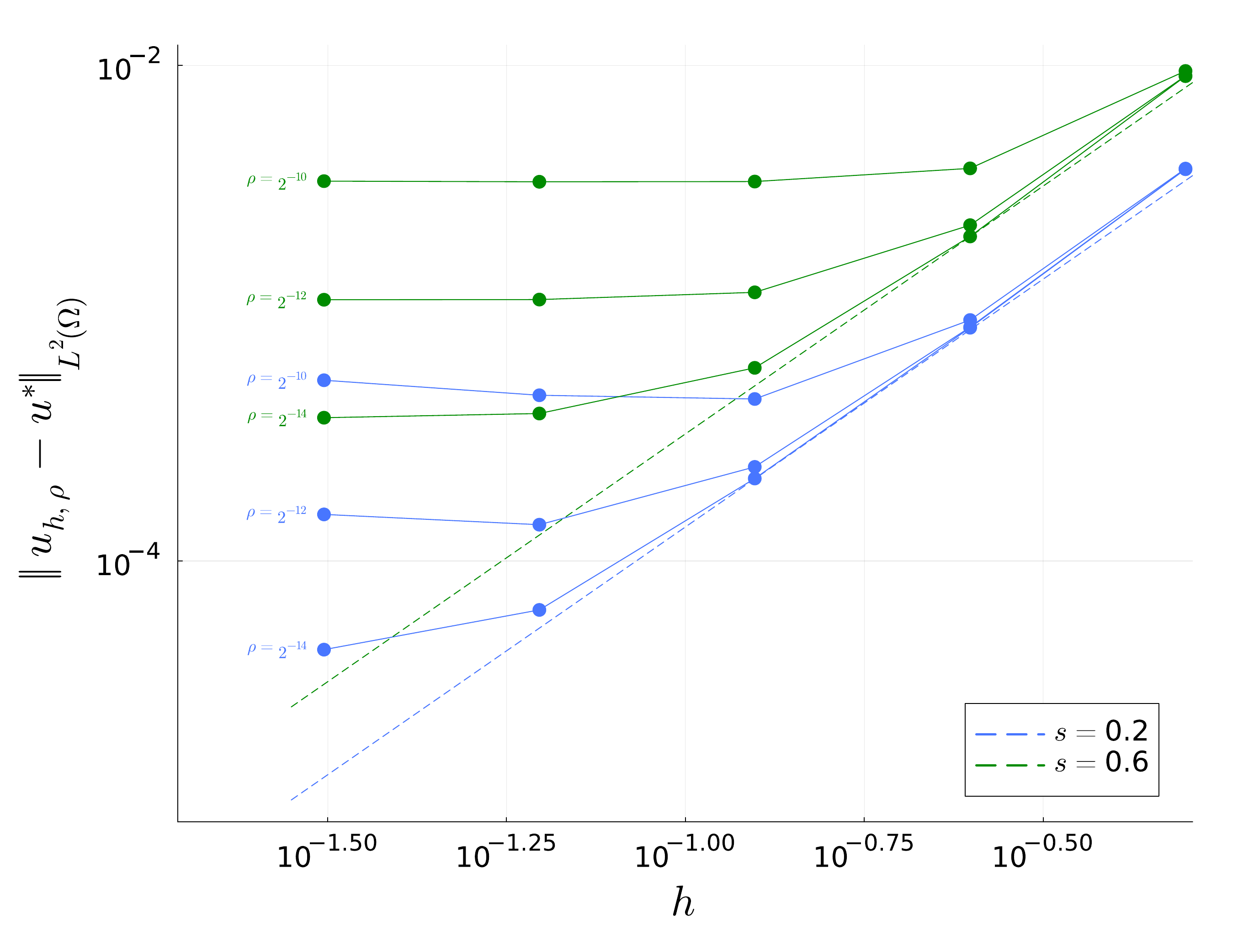}}

  \subfloat[$L^2(\Omega)$ error, dashed lines: $Ch^{2}$.\label{fig:WFEM convergence h rho two dimensions L2 1}]{%
    \includegraphics[width=0.48\textwidth]{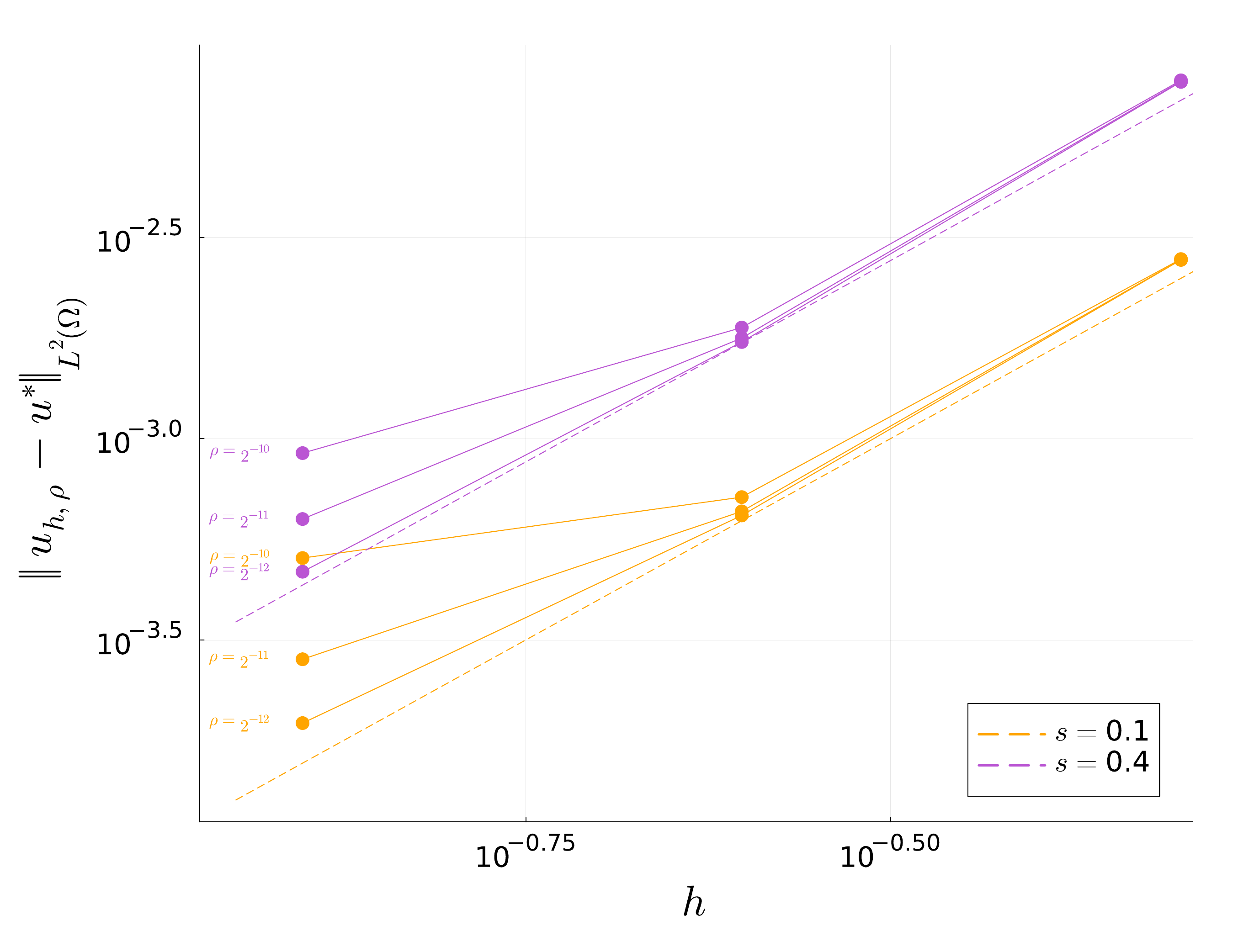}}
  \hfill
  \subfloat[$L^2(\Omega)$ error, dashed lines: $Ch^{2}$.\label{fig:WFEM convergence h rho two dimensions L2 2}]{%
    \includegraphics[width=0.48\textwidth]{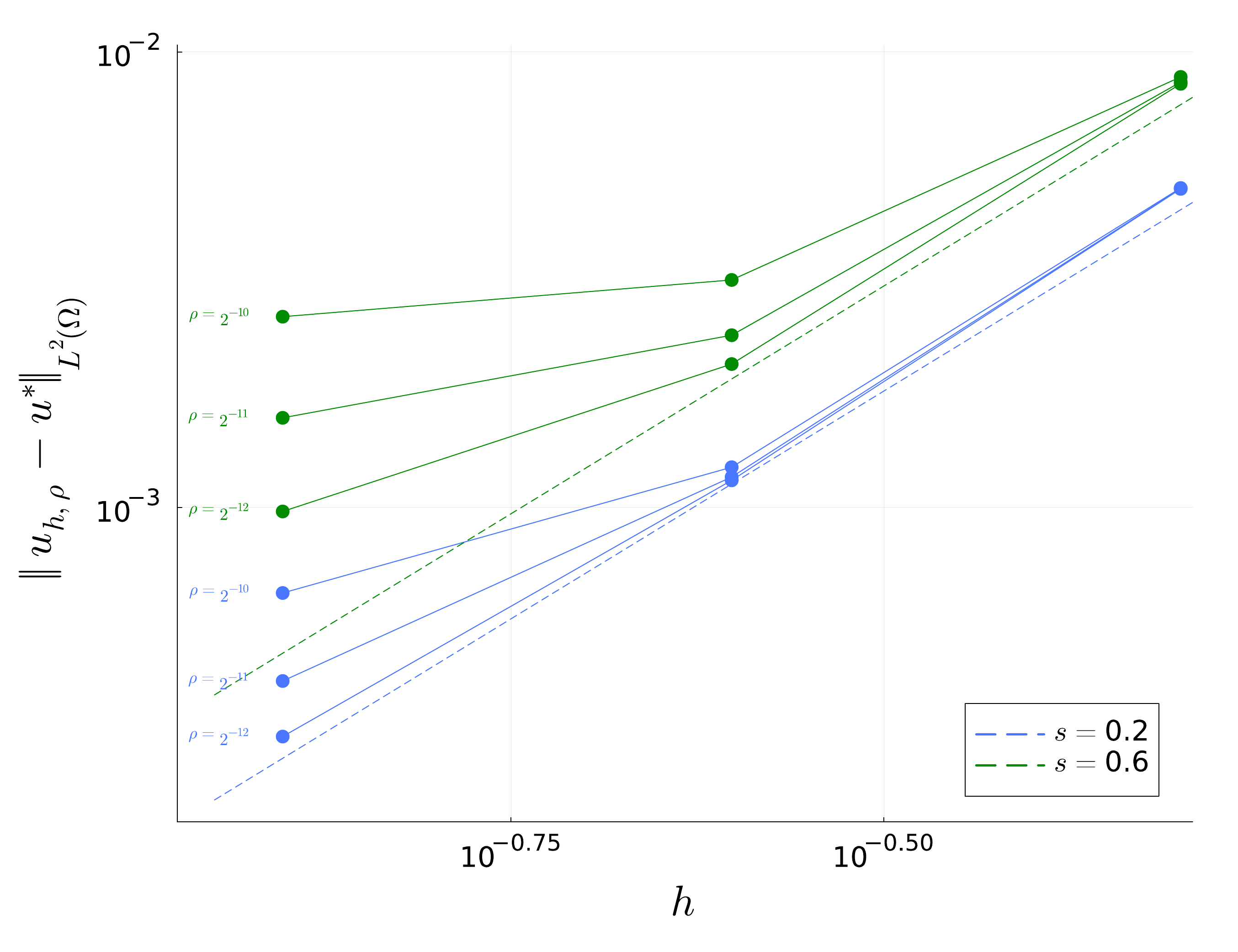}}
  \caption{WFEM $L^2$ errors: \protect\subref{fig:convergence h rho onedimension L2 1}, \protect\subref{fig:convergence h rho onedimension L2 2} for the experiments of Figure~\ref{\articleprefix fig:WFEM convergence h rho onedimension} ($d=1$), and \protect\subref{fig:WFEM convergence h rho two dimensions L2 1}, \protect\subref{fig:WFEM convergence h rho two dimensions L2 2} for those of Figure~\ref{\articleprefix fig:WFEM convergence h rho two dimensions} ($d=2$).}
  \label{fig:WFEM_L2_errors}
\end{figure}

The figures below add to \Cref{\articleprefix sec: numerical experiments}. \Cref{fig:FEM_L2_errors,fig:WFEM_L2_errors} show the $L^2$ errors, and the other figures show the sampled energy errors for $s=0.7, 0.8$.

\begin{figure}[tp]
  \centering
  \subfloat[$s=0.7$\\ Sampled energy error, dashed lines: $Ch^{1/2}$.]{%
    \includegraphics[width=0.48\textwidth]{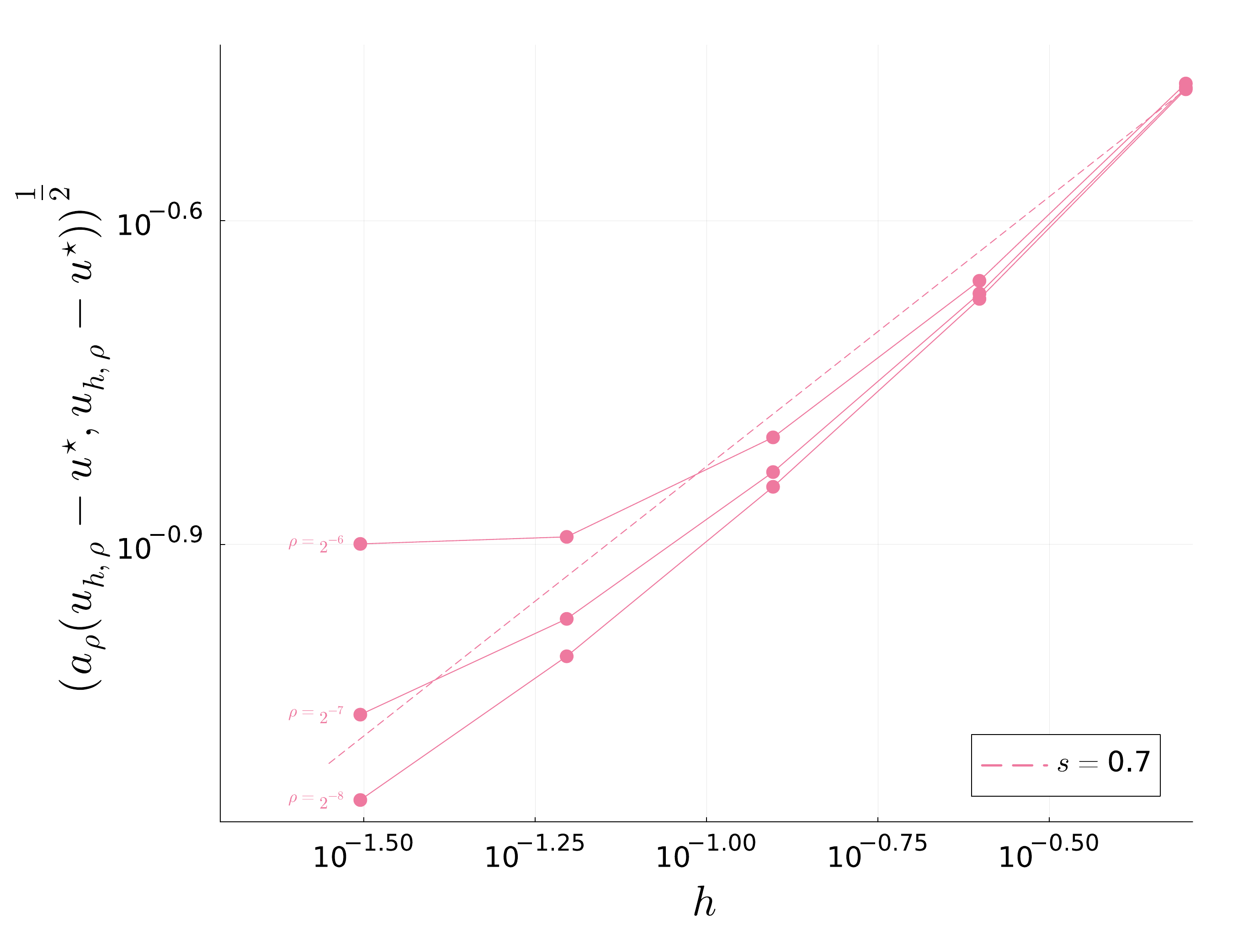}}
  \hfill
  \subfloat[$s=0.8$\\ Sampled energy error, dashed lines: $Ch^{1/2}$.]{%
    \includegraphics[width=0.48\textwidth]{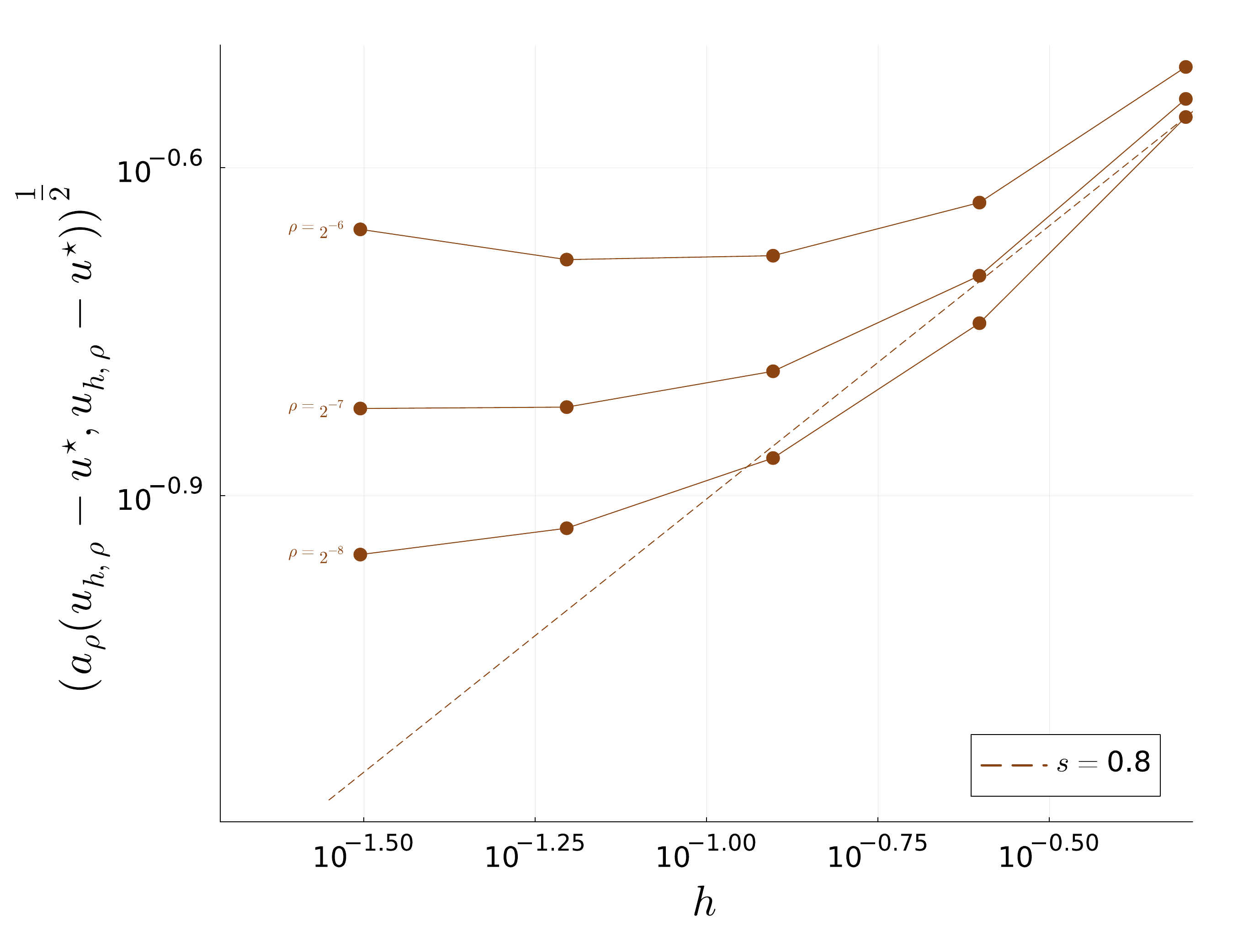}}
  \caption{
    FEM computational errors and dependence on mesh size $h$ and quadrature parameter $\rho$. The simulations were performed for high fractional orders $s=0.7, 0.8$. The computational domain is $\Omega = (-1,1)$, quadrature points are equally spaced for different values of $\rho= 2^{-6}, 2^{-7}, 2^{-8}$.
  }
  \label{fig:FEM convergence h rho onedimension bad s regime}
\end{figure}

\begin{figure}[tp]
  \centering
  \subfloat[$s=0.7$\\ Sampled energy error, dashed lines: $Ch^{1/2}$.\label{fig:convergence h rho twodimensions Hs s=0.7}]{%
    \includegraphics[width=0.48\textwidth]{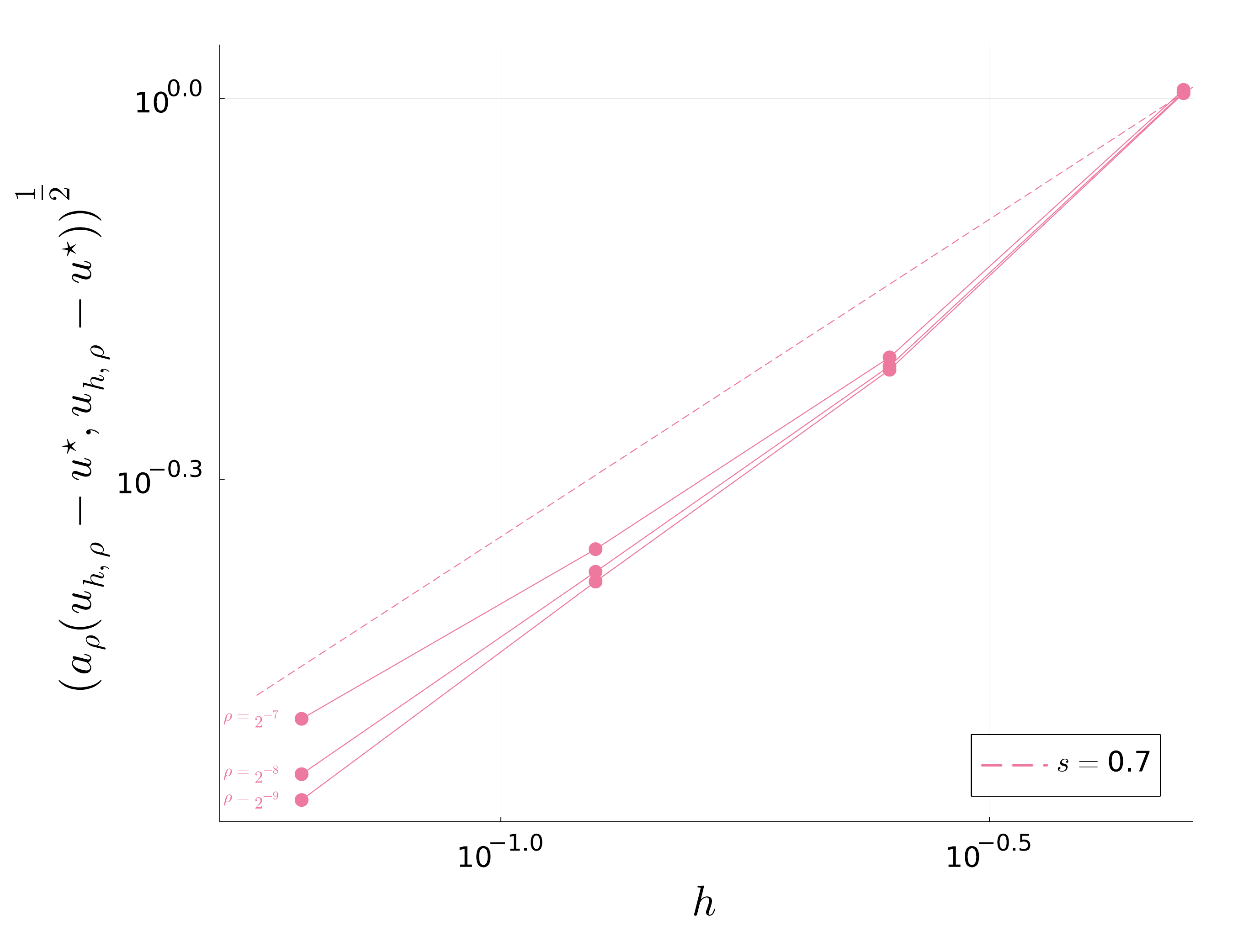}}
  \hfill
  \subfloat[$s=0.8$\\ Sampled energy error, dashed lines: $Ch^{1/2}$.\label{fig:convergence h rho twodimension Hs s=0.8}]{%
    \includegraphics[width=0.48\textwidth]{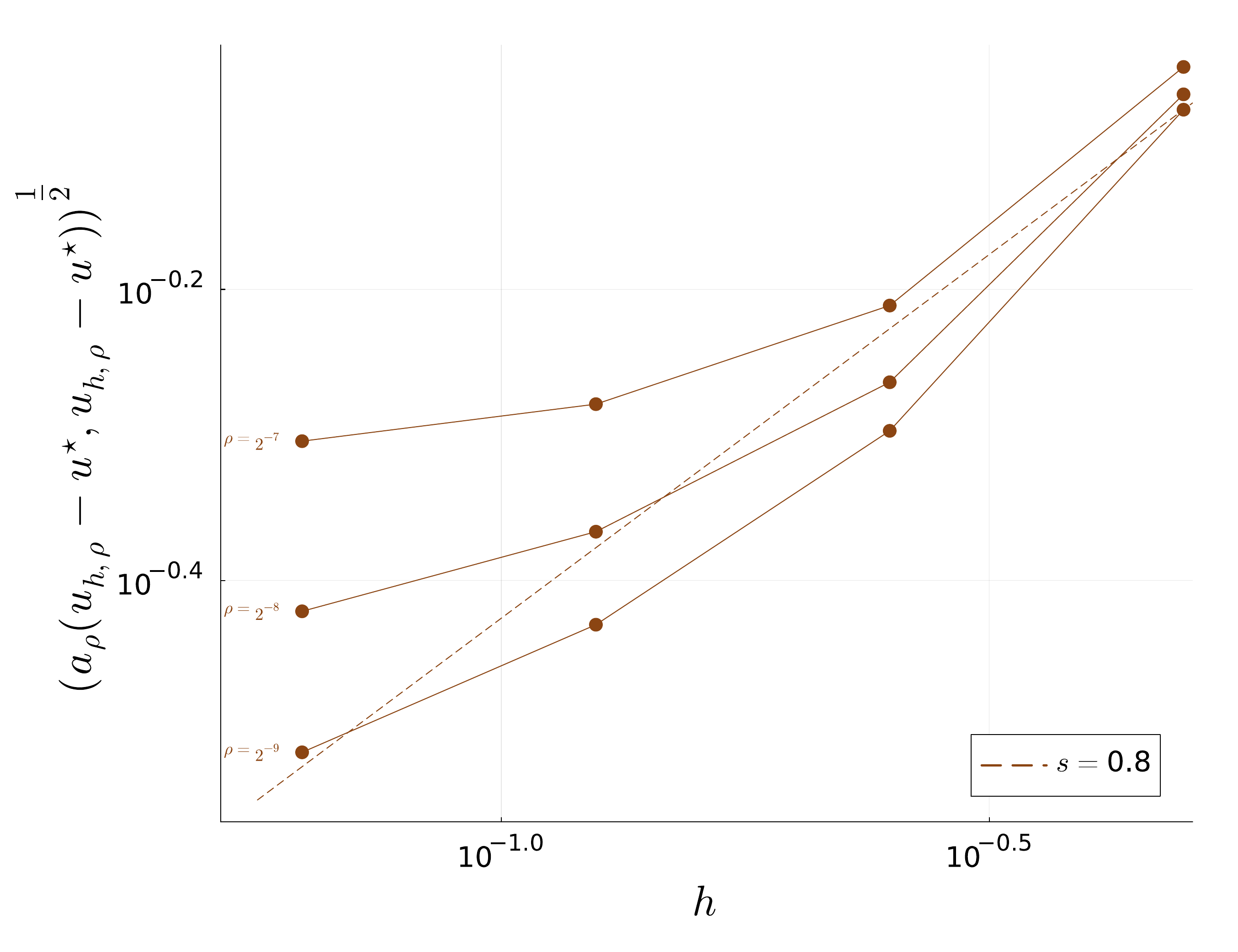}}
  \caption{
    FEM computational errors and dependence on mesh size $h$ and quadrature parameter $\rho$. The simulations were performed for high fractional orders $s=0.7, 0.8$. The computational domain is the inscribed polygon $P_h\subset B_1(0)$, quadrature points are equally spaced for different values of $\rho= 2^{-7}, 2^{-8}, 2^{-9}$. The value of $\varepsilon$ is set to $\rho$ and $R=+\infty$.
  }
  \label{fig:FEM convergence h rho twodimensions bad s regime}
\end{figure}

\begin{figure}[tp]
  \centering
  \subfloat[$s=0.7$\\ Sampled energy error, dashed lines: $Ch^{2-s}$.]{%
    \includegraphics[width=0.48\textwidth]{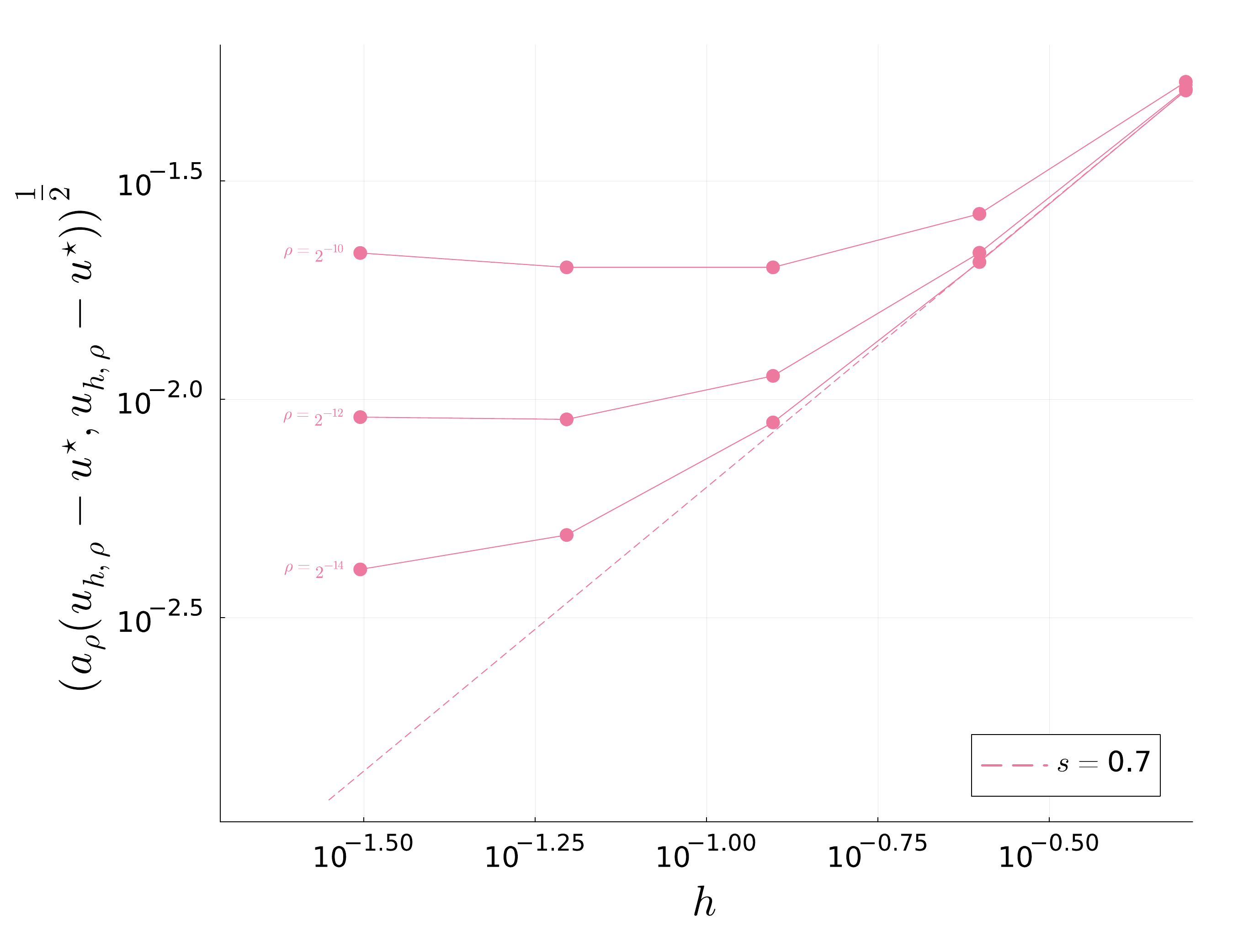}}
  \hfill
  \subfloat[$s=0.8$\\ Sampled energy error, dashed lines: $Ch^{2-s}$.]{%
    \includegraphics[width=0.48\textwidth]{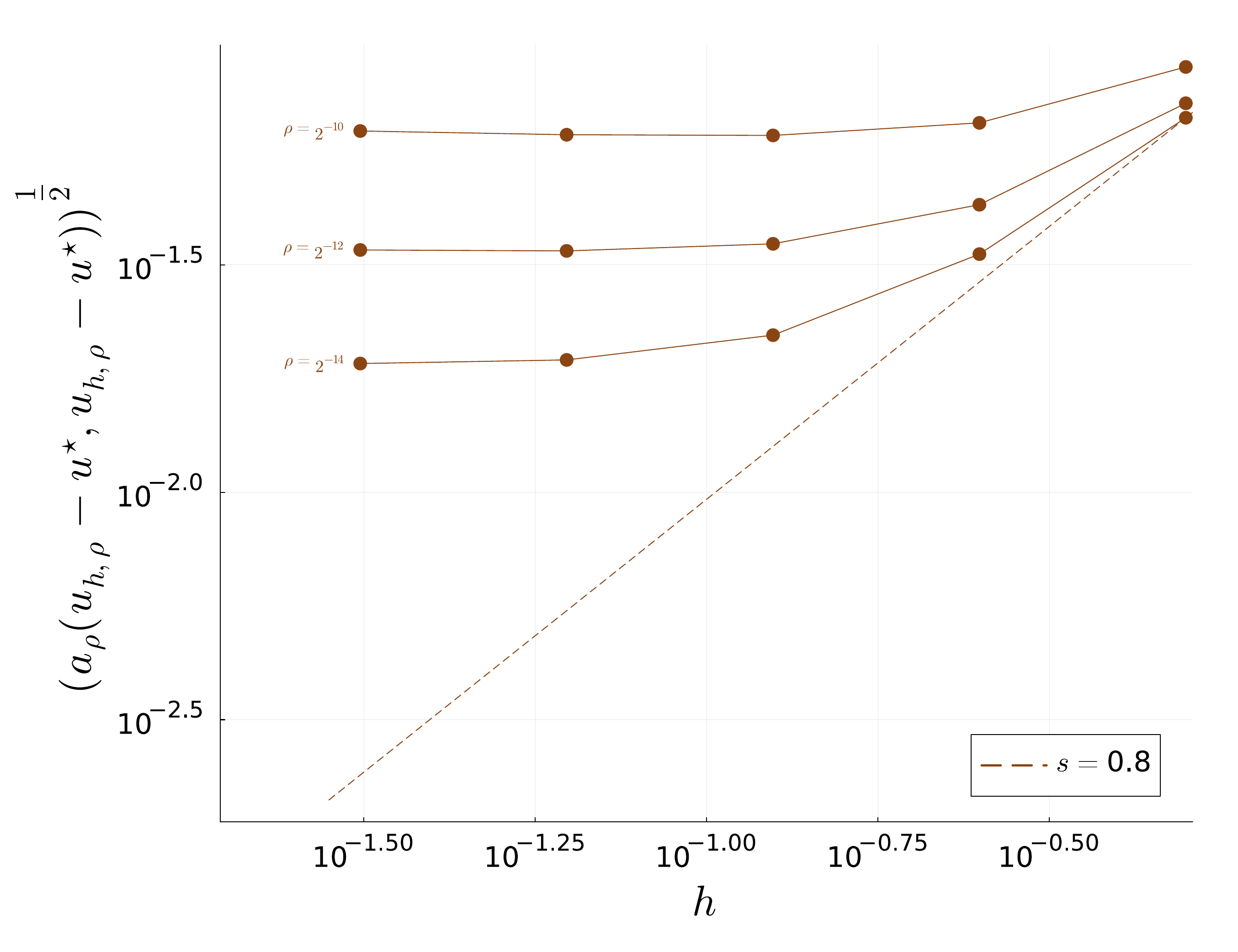}}
  \caption{
    WFEM computational errors and dependence on mesh size $h$ and quadrature parameter $\rho$ in dimension $d=1$. The simulations were performed for high fractional orders $s=0.7,0.8$. The computational domain is $\Omega = (-1,1)$, $\Omega_h = \Omega$. Quadrature points are equally spaced for different values of $\rho= 2^{-10}, 2^{-12}, 2^{-14}$. The value of $\varepsilon$ is set to $\rho$ and $R=+\infty$.
  }
  \label{fig:WFEM convergence h rho onedimension bad s regime}
\end{figure}

\begin{figure}[tp]
  \centering
  \subfloat[$s=0.7$\\ Sampled energy error, dashed lines: $Ch^{2-s}$.\label{fig:WFEM convergence h rho two dimensions Hs s=0.7}]{%
    \includegraphics[width=0.48\textwidth]{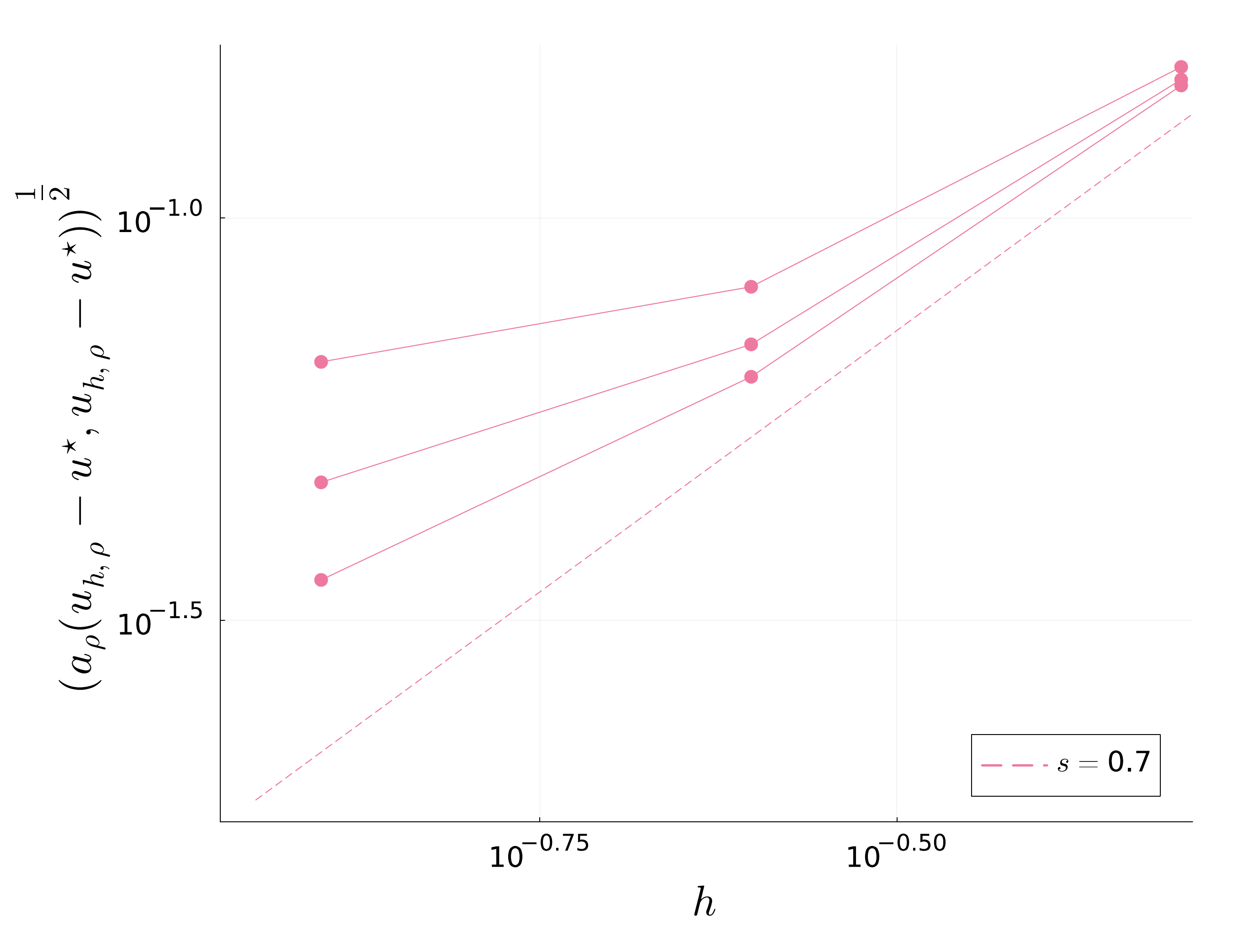}}
  \hfill
  \subfloat[$s=0.8$\\ Sampled energy error, dashed lines: $Ch^{2-s}$.\label{fig:WFEM convergence h rho two dimensions Hs s=0.8}]{%
    \includegraphics[width=0.48\textwidth]{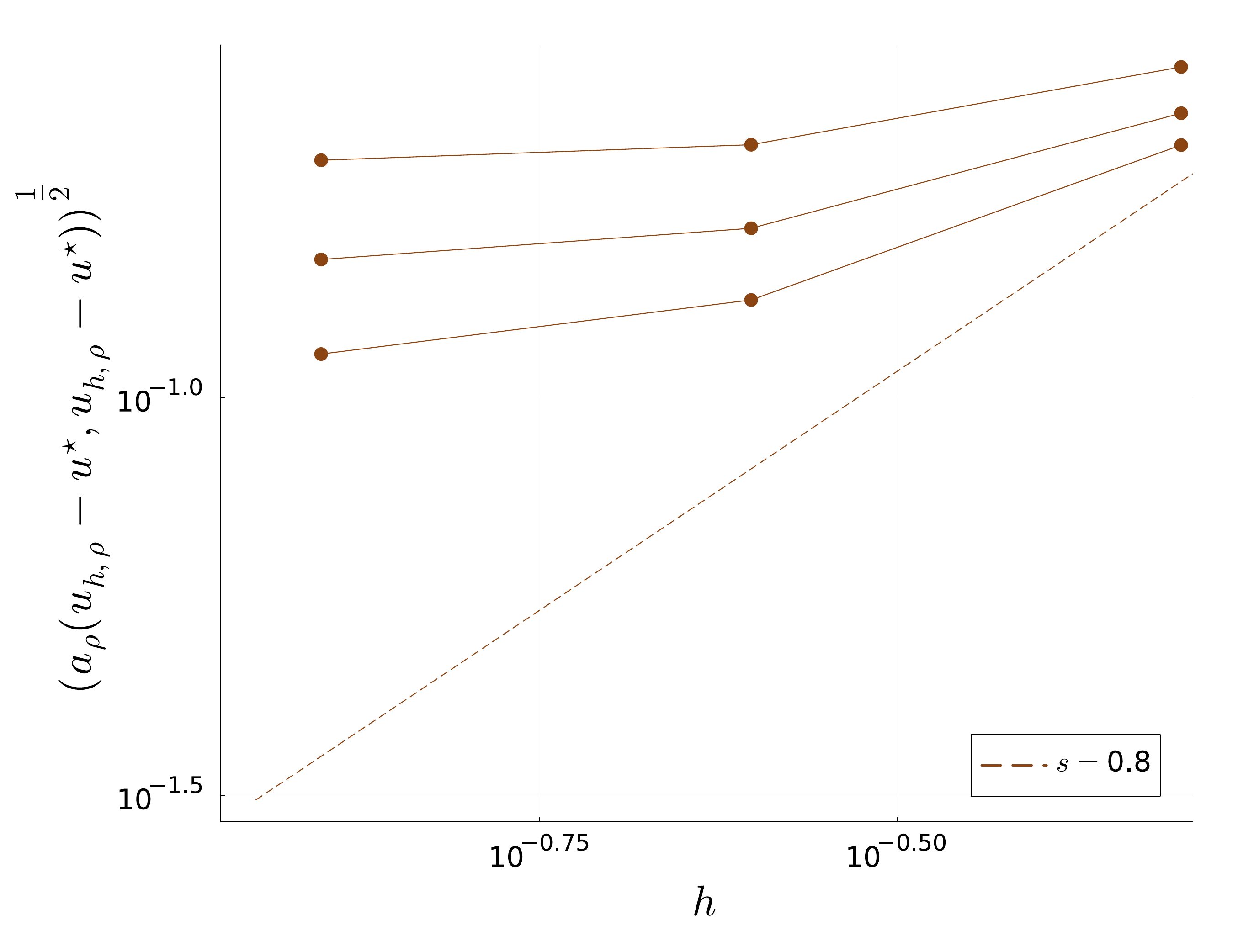}}
  \caption{
    WFEM computational errors and dependence on mesh size $h$ and quadrature parameter $\rho$ in dimension $d=2$. The simulations were performed for high fractional orders $s=0.7, 0.8$. The computational domain is $\Omega = B_1(0) \subset \mathbb{R}^2$, and the mesh consists of the triangles of a uniform mesh of $(-1,1)^2$ that meet $\Omega$. $\Omega_h$ is the interior of their union. Quadrature points are equally spaced for different values of $\rho=2^{-10}, 2^{-11}, 2^{-12}$.
  }
  \label{fig:WFEM convergence h rho two dimensions bad s regime}
\end{figure}